\documentclass[11pt,reqno]{amsart}
\usepackage[a4paper,textwidth=158mm,textheight=247mm,centering,headsep=7mm]{geometry}
\usepackage{amssymb,microtype,enumitem}
\usepackage[colorlinks=true,citecolor=blue,linkcolor=blue,urlcolor=blue,
 pdfauthor={},pdftitle={Computable dimension and effective universality of distributive lattices and Heyting algebras}]{hyperref}
\newtheorem{theorem}{Theorem}[section]
\newtheorem{proposition}[theorem]{Proposition}
\newtheorem{lemma}[theorem]{Lemma}
\newtheorem{corollary}[theorem]{Corollary}
\theoremstyle{remark}
\newtheorem{remark}[theorem]{Remark}
\newcommand{\Fin}{\operatorname{Fin}}
\newcommand{\FC}{\operatorname{FC}}
\newcommand{\DgSp}{\operatorname{DgSp}}
\newcommand{\Iso}{\operatorname{Iso}}
\newcommand{\Dom}{\mathrm{Dom}}
\newcommand{\M}{\mathcal M}
\newcommand{\N}{\mathcal N}
\newcommand{\cA}{\mathcal A}
\newcommand{\cB}{\mathcal B}
\newcommand{\cC}{\mathcal C}
\newcommand{\cD}{\mathcal D}
\newcommand{\cP}{\mathcal P}
\newcommand{\cS}{\mathcal S}
\newcommand{\cT}{\mathcal T}
\newcommand{\cJ}{\mathcal J}

\newcommand{\Lh}{\widehat L}
\newcommand{\Lt}{\widetilde L}
\newcommand{\cE}{\mathcal E}
\newcommand{\cG}{\mathcal G}
\newcommand{\cL}{\mathcal L}
\newcommand{\dotminus}{\mathbin{\dot{-}}}
\newcommand{\emp}{\varnothing}
\newcommand{\sig}{\Sigma^{\mathrm c}_1}
\newcommand{\del}{\Delta^{\mathrm c}_1}
\newcommand{\dd}{\mathbf d}
\setlist[enumerate]{label=\textup{(\roman*)},leftmargin=2.2em,itemsep=2pt,topsep=4pt}
\title[Computable dimension of distributive lattices and Heyting algebras]{Computable dimension and effective universality\\ of distributive lattices and Heyting algebras}
\date{}

\author{Nikolay Bazhenov} 
\address{School of Physical and Mathematical Sciences, Nanyang Technological University, Singapore}
\email{nikolay.bazhenov@ntu.edu.sg}

\author{Keng Meng Ng}
\address{School of Physical and Mathematical Sciences, Nanyang Technological University, Singapore}
\email{kmng@ntu.edu.sg}

\begin{document}
\begin{abstract}
A class of structures is HKSS-complete, in the sense of Hirschfeldt,
Khoussainov, Shore and Slinko, if for every nontrivial countable graph it
contains a nontrivial structure with the same degree spectrum which, when the graph is
computably presentable, also has the same $\dd$-computable dimension for
every Turing degree $\dd$, the same computable dimensions after naming one
element, and the same degree spectra of unary relations, with intrinsically
computably enumerable relations matched by intrinsically computably
enumerable ones. We show that the
class of distributive lattices is HKSS-complete, even when every interval is
required to be finite. This solves a problem of Bazhenov, Frolov, Kalimullin
and Melnikov. The coding also preserves relative
$\Delta^0_\alpha$-categoricity for every computable ordinal $\alpha$.
Consequently, there are computably categorical distributive lattices of
noncomputable Scott rank, and distributive lattices of noncomputable Scott
rank of every finite computable dimension; for every computable successor
ordinal $\alpha$ there are computable distributive lattices of every finite
$\Delta^0_\alpha$-dimension, which extends a result of Bazhenov for
$\alpha\ge4$; and for every $k\ge1$ the index set of the computable
distributive lattices of computable dimension at most $k$ is
$\Pi^1_1$-complete. For effective bi-interpretability the answer depends on
the language: distributive lattices with one named element, and bounded
distributive lattices with both bounds named, are universal for effective
bi-interpretability among countably infinite structures, while no
distributive lattice in the language of meet
and join is effectively bi-interpretable with an infinite set in the empty
language. The bounded lattices used for this are Heyting algebras, and the
classes of bounded distributive lattices, of Heyting algebras, of co-Heyting
algebras and of bi-Heyting algebras, in their usual languages, are
HKSS-complete, and the last three are universal in the same sense. This
answers a
question of Bazhenov, who had proved HKSS-completeness for Heyting algebras
with predicates for the atoms and the coatoms. Every degree spectrum of a
structure in a finite language is the degree spectrum of a distributive
lattice and of a Heyting algebra.
\end{abstract}
\maketitle

\section{Introduction}\label{sec:intro}

One aim of computable structure theory is to compare classes of structures
by the computability-theoretic behaviour of their members. Hirschfeldt,
Khoussainov, Shore and Slinko \cite{HKSS} singled out a list of such
behaviour, showed that several familiar classes realize all of it, and asked
about fields, and Montalb\'an
\cite{Mon} introduced a stronger, uniform form of the same comparison,
universality for effective bi-interpretability. In this paper we determine where
distributive lattices stand in both comparisons, and we answer Bazhenov's question
whether Heyting algebras are complete in the sense of Hirschfeldt,
Khoussainov, Shore and Slinko.

\subsection{Computable dimension and HKSS-completeness}\label{sec:intro-hkss}

Goncharov defined the \emph{computable dimension} of a computable structure
as the number of its computable copies up to computable isomorphism (see
\cite[Section~12.6]{AK}); a structure is \emph{computably categorical} if its
computable dimension is $1$. The \emph{$\dd$-computable dimension}, for a
Turing degree $\dd$, counts computable copies up to $\dd$-computable
isomorphism \cite[Definition~1.2]{HKSS}, and the
\emph{$\Delta^0_\alpha$-dimension} counts them up to $\Delta^0_\alpha$
isomorphism. A computable structure $\cA$ is \emph{relatively
$\Delta^0_\alpha$-categorical} if every copy $\cB$ of $\cA$ is isomorphic to
$\cA$ via an isomorphism that is $\Delta^0_\alpha$ relative to the atomic
diagram of $\cB$, a notion that goes back to Ash, Knight, Manasse and Slaman
\cite{AKMS} and Chisholm \cite{Chi} (see \cite[Chapter~10]{AK}). Degree
spectra of structures are as in \cite{HKSS}, and degree spectra of relations
on computable structures as in \cite{HKSS} and \cite[Chapter~11]{AK}. The
precise conventions are in Section~\ref{sec:copies}.

For many familiar classes the computable dimension of a computable member is
always $1$ or $\omega$: algebraically closed and real closed fields, linear
orders, Boolean algebras and $\Delta^0_2$-categorical structures
\cite[Theorem~1.3]{HKSS}, abelian $p$-groups, and trees \cite{LMMS,Mil}. For abelian
$p$-groups this is due to Goncharov (see \cite[Section~1.2 and the proof of
Theorem~1.5]{MN}), for linear orders to Dzgoev and Goncharov and,
independently, to Remmel, and for Boolean algebras to Goncharov (see
\cite[Theorems~12.11 and 12.13]{AK} and \cite[Theorem~1.3]{HKSS}).
Hirschfeldt, Khoussainov, Shore and Slinko list abelian groups in general
there. For all abelian groups, however, this is a conjecture of Goncharov. It
had been verified for broad subclasses, and Melnikov and Ng proved it for
torsion groups, which left the case of mixed groups of finite rank open
\cite[Section~1.2 and Theorem~1.5]{MN}. Melnikov's recent preprint
\cite{Mel} contains further results on the categoricity of computable
abelian groups, including examples of mixed groups of rank one; we return to
it after Corollary~\ref{cor:index}. On the other hand,
Goncharov \cite{Gon} constructed computable structures of every finite
computable dimension (see \cite[Section~12.6]{AK}). Hirschfeldt,
Khoussainov, Shore and Slinko \cite[Definition~1.21]{HKSS} call a class
\emph{complete with respect to degree spectra of nontrivial structures,
effective dimensions, expansion by constants, and degree spectra of
relations} if for every nontrivial countable graph it contains a nontrivial
structure with the same degree spectrum which, when the graph is computably
presentable, also has the same $\dd$-computable dimension for every $\dd$,
the same computable dimensions after naming one element, and the same degree
spectra of unary relations, an intrinsically c.e.\ relation being matched by
an intrinsically c.e.\ one (Section~\ref{sec:copies}). Here graphs are
directed, and a structure is nontrivial if no finite set of its elements has
the property that every permutation fixing it pointwise is an automorphism
\cite[Definition~1.18]{HKSS}. Montalb\'an \cite[Definition~4.6]{Mon} calls
such a class \emph{HKSS-complete}, stating the definition for all nontrivial
structures in place of graphs; we use the version of \cite{HKSS}.
Hirschfeldt, Khoussainov, Shore and Slinko proved that symmetric irreflexive
graphs, partial orders, lattices, rings
with zero-divisors, integral domains, commutative semigroups and $2$-step
nilpotent groups are HKSS-complete \cite[Theorem~1.22]{HKSS}. They noted
that, by the results on dimension above, this cannot be extended from
partial orders to linear orders or from lattices to Boolean algebras, and
they asked about fields. Miller, Poonen, Schoutens and Shlapentokh showed
that fields are HKSS-complete \cite[Theorem~1.8]{MPSS}; their coding also
preserves relative $\Delta^0_\alpha$-categoricity, and they deduced that the
index set of computably categorical computable fields is $\Pi^1_1$-complete
\cite[Theorems~9.4 and 9.6]{MPSS}.

Distributive lattices lie between the lattices, which are HKSS-complete,
and the linear orders and Boolean algebras, which are not. Bazhenov, Frolov,
Kalimullin and Melnikov \cite[Section~1]{BFKM} stated as a Problem whether
the class of distributive lattices is universal from the
computability-theoretic point of view, more formally, whether it is
HKSS-complete. They
constructed a distributive lattice whose degree spectrum consists of the
nonzero degrees \cite[Theorem~1.1]{BFKM}, and a computably categorical
computable distributive lattice that is not relatively
$\Delta^0_2$-categorical \cite[Theorem~1.2]{BFKM}. They regarded these
results as evidence that distributive lattices could be universal, and left
the question open. Kalimullin, Selivanov and Frolov list the question in its
spectral form as open in their survey \cite[Sections~2.1 and 4.3]{KSF},
together with abelian groups and ordered fields, and note that the lattices
constructed by Hirschfeldt, Khoussainov, Shore and Slinko are not
distributive \cite[Section~4.3]{KSF}. In that survey structures are
countably infinite unless stated otherwise, languages are finite, and the spectrum of a structure is
the set of degrees $\dd$ such that the structure has a $\dd$-computable copy;
HKSS-completeness, which we prove, concerns the degree spectra of nontrivial
countable graphs in the sense of \cite{HKSS}. We return to the spectral form
of the question after Corollary~\ref{cor:spectra}.

Several results on computable distributive lattices preceded this one.
Turlington \cite[Theorem~3.2.1]{Turl} realized every upper cone of degrees as
the degree spectrum of a distributive lattice, of a pseudocomplemented
lattice and of a Heyting algebra, and showed that a Heyting
algebra can be computably categorical as a Heyting algebra but not as a
distributive lattice \cite[Theorems~4.3.8 and 4.3.9]{Turl}. Bazhenov
\cite{Baz17} constructed, for every computable successor ordinal
$\alpha\ge4$ and every $n\ge1$, a computable distributive lattice of
$\Delta^0_\alpha$-dimension $n$; the cases $\alpha\le3$, including computable
dimension itself, were not covered. Bazhenov, Mustafa and Yamaleev \cite{BMY}
showed that, for every computable successor ordinal $\alpha$,
$\Delta^0_\alpha$ isomorphism of computable distributive lattices is a
$\Sigma^0_{\alpha+2}$-complete equivalence relation. Bazhenov proved that the class of Heyting algebras with unary predicates for
the atoms and the coatoms, in the language $\{\vee,\wedge,\to,0,1\}$ with
these two predicates, is HKSS-complete and that every degree spectrum is the
degree spectrum of one of its members \cite{BazJLLI}; for the scope of such
statements see the discussion after Corollary~\ref{cor:spectra}. These
algebras are distributive lattices, but the extra symbols change which
copies and isomorphisms have to be controlled, as Turlington's example shows;
so these results do not apply to distributive lattices in the language
$\{\wedge,\vee\}$. For Heyting algebras in their usual language, Bazhenov
asked whether the class is HKSS-complete \cite[p.~1178]{OWR}; we answer
this question in Section~\ref{sec:intro-heyting}. Recently, Bazhenov, Kalimullin and Schwidefsky
\cite{BKS} gave an effective version of Stone duality; under it, a
countable distributive meet-semilattice that is not automorphically trivial
has the same degree spectrum as its dual space, and the same holds for
distributive lattices \cite[Corollary~32]{BKS}.

Our main result answers the problem of Bazhenov, Frolov, Kalimullin and
Melnikov positively. Graphs are simple, that is, symmetric and irreflexive,
except in the definition of HKSS-completeness. For a tuple
$\bar v=(v_1,\dots,v_k)$ we write $p_{\bar v}=(p_{v_1},\dots,p_{v_k})$, and
$\dim_{\dd}$ denotes $\dd$-computable dimension.

\begin{theorem}\label{thm:main}
There is a procedure that, uniformly in the atomic diagram of a countably
infinite graph $G$, computes a distributive lattice $L(G)$ in which every
interval is finite, together with elements $p_v\in L(G)$ for the vertices
$v$ of $G$, such that the following hold.
\begin{enumerate}
\item For graphs $G$ and $G'$, every isomorphism $f\colon G\to G'$ induces an
isomorphism $L(f)\colon L(G)\to L(G')$ with $L(f)(p_v)=p_{f(v)}$, and every
isomorphism $L(G)\to L(G')$ equals $L(f)$ for exactly one isomorphism
$f\colon G\to G'$.
\item $L(G)$ is nontrivial, and if $G$ is nontrivial, then
$\DgSp(L(G))=\DgSp(G)$.
\item If $G$ is computable, then
$\dim_{\dd}(G,\bar v)=\dim_{\dd}(L(G),p_{\bar v})$ for every Turing degree
$\dd$ and every finite, possibly empty, tuple $\bar v$ of vertices.
\item If $G$ is computable, then for every computable ordinal $\alpha\ge1$,
$L(G)$ is relatively $\Delta^0_\alpha$-categorical if and only if $G$ is.
\item If $G$ is computable, $r\ge1$ and $S\subseteq V(G)^r$, then
$U_S=\{p_{\bar v}:\bar v\in S\}$ satisfies
$\DgSp_{L(G)}(U_S)=\DgSp_G(S)$, and $U_S$ is intrinsically c.e.\ if $S$ is.
\end{enumerate}
Consequently, the class of distributive lattices in which every interval is
finite is HKSS-complete. In particular, the class of distributive lattices is
HKSS-complete.
\end{theorem}

Theorem~\ref{thm:main} is proved in Section~\ref{sec:recover}. Clause (iii)
contains more than HKSS-completeness asks for: after naming any finite tuple
of vertices, the $\dd$-computable dimension is preserved for every degree
$\dd$. The intervals of $L(G)$ are of a special kind: each is isomorphic to the lattice of
down-sets of a finite partial order with no three-element chain
(Proposition~\ref{prop:intervals}). So the class of distributive lattices
in which every interval has this form is HKSS-complete as well.

Through Montalb\'an's coding of structures into graphs
(Theorem~\ref{thm:graphs}, from \cite[proof of Theorem~VI.27]{MonB}), Theorem~\ref{thm:main} transfers results proved for
arbitrary structures to distributive lattices. Turetsky \cite[Theorem~2]{Tur}
constructed a computably categorical structure of noncomputable Scott rank,
answering a question of Downey, Kach, Lempp, Lewis-Pye, Montalb\'an and
Turetsky \cite[Question~1.3]{DKLLMT} (by \cite[Proposition~1]{Tur}), and a structure of computable
dimension $2$ with two computable copies between which there is no
hyperarithmetical isomorphism \cite[Corollary~3]{Tur}. By
\cite[Proposition~1]{Tur}, a computable structure has noncomputable Scott
rank if and only if it is not relatively $\Delta^0_\alpha$-categorical for
any computable ordinal $\alpha$. Goncharov, Harizanov, Knight, McCoy, Miller
and Solomon \cite[Theorem~6.3]{GHKMMS} constructed, for every computable successor ordinal
$\alpha$ and every $n\ge1$, a computable structure of
$\Delta^0_\alpha$-dimension $n$. Downey, Kach, Lempp, Lewis-Pye, Montalb\'an
and Turetsky showed that the index set of computably categorical computable
structures is $\Pi^1_1$-complete \cite[Theorem~5.2]{DKLLMT}; the same holds
for fields \cite[Theorem~9.6]{MPSS} and for Heyting algebras with predicates for
the atoms and the coatoms \cite{BazICLA}. Since clause (iii) holds for every degree,
and the coding is uniform, we obtain the following corollaries, which are
proved in Section~\ref{sec:recover}.

\begin{corollary}\label{cor:turetsky}
There are computable distributive lattices, in which every interval is
finite, with each of the following properties.
\begin{enumerate}
\item Computably categorical, of noncomputable Scott rank, and not
relatively $\Delta^0_\alpha$-categorical for any computable ordinal
$\alpha\ge1$.
\item Of computable dimension $2$, with two computable copies between which
there is no hyperarithmetical isomorphism.
\item For each $n\ge1$: of computable dimension $n$ and of noncomputable
Scott rank.
\end{enumerate}
\end{corollary}

\begin{corollary}\label{cor:delta}
For every computable successor ordinal $\alpha$ and every $n\ge1$ there is a
computable distributive lattice, in which every interval is finite, of
$\Delta^0_\alpha$-dimension $n$.
\end{corollary}

\begin{corollary}\label{cor:index}
For every $k\ge1$, the index set of the computable distributive lattices of
computable dimension at most $k$ is $\Pi^1_1$-complete under many-one
reductions. The same holds for the index set of the computable distributive
lattices of computable dimension at most $k$ in which every interval is
finite.
\end{corollary}

Corollary~\ref{cor:turetsky}(i) strengthens \cite[Theorem~1.2]{BFKM}, a
computably categorical distributive lattice that is not relatively
$\Delta^0_2$-categorical. It has no counterpart for abelian groups: Melnikov
has recently shown that every computably categorical abelian group is
relatively $\Delta^0_\alpha$-categorical for some computable ordinal $\alpha$,
which depends on the group \cite[Theorem~A]{Mel}, and, more generally, that if
$\cA$ is a computable abelian group and $\bar c$ is a finite tuple of elements
of $\cA$ such that $(\cA,\bar c)$ has finite computable dimension, then $\cA$
and $(\cA,\bar c)$ are relatively $\Delta^0_\alpha$-categorical for some
computable ordinal $\alpha$ \cite[Theorem~B]{Mel}. So no
coding of graphs into abelian groups preserves computable dimension and
relative $\Delta^0_\alpha$-categoricity, as the coding of
Theorem~\ref{thm:main} does by (iii) and (iv): it would take the graph used in
the proof of Corollary~\ref{cor:turetsky}(i) to a computably categorical
abelian group that is not relatively $\Delta^0_\alpha$-categorical for any
computable ordinal $\alpha$. Melnikov proved this kind of non-universality
for Turetsky's structure $\cT$: there is no map, defined on a class of
computable structures containing $\cT$, that takes each of them to a
computable abelian group, possibly with finitely many named constants,
preserves computable categoricity, and is such that a structure is
relatively $\Delta^0_\beta$-categorical for some computable ordinal $\beta$
whenever its image is relatively $\Delta^0_\alpha$-categorical for some
computable ordinal $\alpha$ \cite[Theorem~C and the remark after it]{Mel}. Corollary~\ref{cor:delta}
extends Bazhenov's result
\cite{Baz17} for $\alpha\ge4$ to all computable successor ordinals. For $k=1$,
Corollary~\ref{cor:index} says that the index set of computably categorical
computable distributive lattices is $\Pi^1_1$-complete; in particular it is
not hyperarithmetical.

These results place the distributive lattices on the same side as graphs,
lattices and fields, while their subclasses of linear orders, of Boolean
algebras and of generalized Boolean algebras (Section~\ref{sec:intro-ideas})
are not HKSS-complete. So, within the lattices, distributivity does not
separate the HKSS-complete classes from the others.

\subsection{Effective bi-interpretability}\label{sec:intro-ebi}

Montalb\'an \cite[Definitions~5.1 and 5.2]{Mon} defined an \emph{effective
interpretation} of a structure $\cB$ in a structure $\cA$: a domain of
tuples of elements of $\cA$, definable in $\cA$ by computable infinitary
$\Sigma_1$ formulas without parameters, with an equivalence relation and
relations interpreting the symbols of $\cB$ that are definable in the same
way together with their complements. The structures are \emph{effectively bi-interpretable} if each
is effectively interpreted in the other and the two composition isomorphisms
are definable in the same way. Harrison-Trainor, Melnikov, Miller and
Montalb\'an \cite[Definitions~1--3]{HTMM} require the domain to be definable
together with its complement as well, and we use this form
(Section~\ref{sec:interp}). They showed that effective bi-interpretability in
this form is equivalent \cite[Theorems~9 and 12]{HTMM} to the existence of
computable functors between the categories of copies of the two structures that are
inverse to each other up to effective natural isomorphisms that satisfy a
coherence condition, and that this equivalence is uniform (Section~\ref{sec:interp}).
Effectively bi-interpretable countably infinite structures have copies
computable in the same sets and, when they are computably presentable, the same
$\dd$-computable dimension for every degree $\dd$ and the same relative
$\Delta^0_\alpha$-categoricity for every computable ordinal $\alpha$
(Lemma~\ref{lem:ebi}). So they have the same degree spectrum when both are
nontrivial, and, when they are computably presentable, they agree on whether
their Scott rank is computable \cite[Proposition~1]{Tur}. Montalb\'an lists
related shared properties \cite[Lemma~5.3]{Mon}, among them the degree
spectrum, taken there as the set of degrees that compute a copy, the
computable dimension, and the Scott rank in his own normalization. In our
conventions (Section~\ref{sec:copies}) the exact degree spectrum and the exact
Scott rank are not preserved. The complete graph $K_\omega$ on $\omega$ has
degree spectrum $\{\mathbf 0\}$ and Scott rank $1$. The structure
$(L(K_\omega),m)$ of Theorem~\ref{thm:ebi}(i) below is computably presentable
and nontrivial, so its degree spectrum contains every degree, and its Scott
rank is at least $2$, since it has two elements above $m$ that satisfy the
same atomic formulas but are not automorphic, the intervals from $m$ to them
having $2$ and $4$ elements. A class is \emph{universal}, or \emph{on top}, for
effective bi-interpretability if every structure is effectively
bi-interpretable, by formulas that depend only on its language, with a
member of the class \cite[Definition~5.4]{Mon}; in this paper we require this
for countably infinite structures (Section~\ref{sec:interp}).

Simple graphs, partial orders and lattices are universal for effective
bi-interpretability \cite[Section~5.2]{Mon}, \cite[Section~1]{HTMM}, and so
are fields, by the work of Miller, Poonen, Schoutens and Shlapentokh
\cite{MPSS}; see \cite[Section~1]{HTMM}. Integral domains, commutative semigroups and
$2$-step nilpotent groups become universal once a finite set of constants is
added to their language \cite[Section~5.2]{Mon}, \cite[Section~1]{HTMM}, and
Harrison-Trainor and Ho showed that finitely generated groups are universal
among finitely generated structures after naming finitely many constants
\cite[Theorem~1.1]{HTHo}. Whether constants are needed is thus part of the
classification. For distributive lattices the answer depends on the
language, and one constant is enough. The element $m$ below is defined in
Section~\ref{sec:lattice}; it is fixed by all automorphisms of $L(G)$.

\begin{theorem}\label{thm:ebi}
\begin{enumerate}
\item For every countably infinite graph $G$, the structures $G$ and
$(L(G),m)$ are effectively bi-interpretable, by formulas that do not depend
on $G$.
\item For every countably infinite graph $G$ there is a bounded distributive
lattice $\Lh(G)$, computable uniformly in $D(G)$, such that $G$ and
$(\Lh(G),0,1)$ are effectively bi-interpretable, by formulas that do not
depend on $G$.
\item No distributive lattice in the language $\{\wedge,\vee\}$ is
effectively bi-interpretable with the infinite pure set, the structure with
universe $\omega$ in the empty language.
\end{enumerate}
Consequently, the class of distributive lattices with one named element and
the class of bounded distributive lattices with both bounds named are
universal for effective bi-interpretability, and the class of distributive
lattices in the language $\{\wedge,\vee\}$ is not.
\end{theorem}

Theorem~\ref{thm:ebi} is proved in Section~\ref{sec:pure}. For instance, the
complete graph on $\omega$ and the infinite pure set are effectively
bi-interpretable, each being interpreted in the other on the same universe
with the edge relation read as inequality; so by (iii) and
Lemma~\ref{lem:trans}, no distributive lattice in the language
$\{\wedge,\vee\}$ is effectively bi-interpretable with the complete graph.
Theorem~\ref{thm:main} does not conflict with (iii), because HKSS-completeness
does not require a uniform decoding: in each copy of $L(G)$ the element $m$ is a single element,
fixed by all isomorphisms, and its position can be fixed separately for each
copy.

\subsection{Heyting algebras}\label{sec:intro-heyting}

A \emph{Heyting algebra} is a bounded lattice with a binary operation $\to$
such that $a\wedge z\le c$ if and only if $z\le a\to c$, for all $a$, $c$ and
$z$; we use the language $\{\wedge,\vee,\to,0,1\}$. Dually, a \emph{co-Heyting algebra} is a bounded lattice with
a binary operation $\dotminus$, the \emph{pseudo-difference}, such that
$a\dotminus c\le z$ if and only if $a\le c\vee z$, in the language
$\{\wedge,\vee,\dotminus,0,1\}$, and a \emph{bi-Heyting algebra} is a bounded
lattice with both operations, in the language
$\{\wedge,\vee,\to,\dotminus,0,1\}$. Bi-Heyting algebras were studied by
Rauszer, under the name semi-Boolean algebras \cite{Rau71,Rau}; we follow Reyes and
Zolfaghari \cite{RZ} in calling them bi-Heyting algebras. These algebras are
distributive lattices, and their operations are determined by the order, so
the isomorphisms between two of them are exactly the isomorphisms between
their lattice reducts (Section~\ref{sec:heyting}). The language still decides
which copies are computable: by Turlington's example
(Section~\ref{sec:intro-hkss}), a computable copy of the lattice reduct of a
Heyting algebra need not compute the implication.

Bazhenov asked whether the class of Heyting algebras is universal in the
sense of Hirschfeldt, Khoussainov, Shore and Slinko, that is, HKSS-complete,
and proposed restricted versions of the question, for example whether
computable Heyting algebras realize all categoricity spectra
\cite[p.~1178]{OWR}. The \emph{categoricity spectrum} of a computable
structure $\cA$, a notion of Fokina, Kalimullin and Miller \cite{FKM}, is the
set of Turing degrees $\dd$ such that every computable copy of $\cA$ is
isomorphic to $\cA$ via a $\dd$-computable isomorphism, that is, such that
$\dim_{\dd}(\cA)=1$. For
the Heyting algebras with predicates for the atoms and the coatoms he proved
HKSS-completeness \cite{BazJLLI}, as described in
Section~\ref{sec:intro-hkss}. He also proved that the class of modal algebras
is HKSS-complete \cite[Theorem~1]{BazSEMR}, and asked the same question for
closure algebras \cite[Section~4]{BazSEMR}.

Theorem~\ref{thm:main} does not answer Bazhenov's question. The lattice
$L(G)$ has no least or greatest element, and adding bounds to it does not
give a Heyting algebra: for a vertex $v$ of $G$, the elements $z$ with
$p_v\wedge z\le m$ have no largest element. Indeed, in Section~\ref{sec:lattice} the elements
of $L(G)$ are pairs $(A,B)$ of finite sets of vertices and of edges of a graph
$H$ whose vertices include those of $G$, with $m=(\emp,\emp)$,
$p_v=(\{v\},\emp)$ and $(A,B)\wedge(A',B')=(A\cap A',B\cup B')$. So these
$z$ are the $(A,B)$ with $v\notin A$ and the new least element; every $(A,\emp)$ with $A$ finite and
$v\notin A$ is one of them and lies below $(A\cup\{x\},\emp)$ for every
vertex $x\notin A\cup\{v\}$, and the new greatest element is not one of them,
since its meet with $p_v$ is $p_v$. The bounded lattice $\Lh(G)$ of
Theorem~\ref{thm:ebi}(ii) is a Heyting algebra, and we show that it behaves
like $L(G)$ in each of its languages. It is not a co-Heyting algebra, and for
bi-Heyting algebras we use a larger lattice $\Lt(G)$, defined in
Section~\ref{sec:hatlattices}. In $\Lh(G)$ and $\Lt(G)$ we also write
$p_v=(\{v\},\emp)$.

\begin{theorem}\label{thm:heyting}
For every countably infinite graph $G$, the bounded distributive lattice
$\Lh(G)$ is a Heyting algebra whose implication is computable uniformly in
$D(G)$, and there is a bi-Heyting algebra $\Lt(G)$, computable uniformly in
$D(G)$, that contains $\Lh(G)$ as a sublattice with the same bounds, such
that the following hold.
\begin{enumerate}
\item Statements \textup{(i)--(v)} of Theorem~\ref{thm:main} hold with
$L(G)$ replaced by $\Lh(G)$, in each of the languages $\{\wedge,\vee\}$,
$\{\wedge,\vee,0,1\}$ and $\{\wedge,\vee,\to,0,1\}$, and with $L(G)$ replaced
by $\Lt(G)$, in the language $\{\wedge,\vee,\to,\dotminus,0,1\}$.
\item $G$ is effectively bi-interpretable with the Heyting algebra $\Lh(G)$
and with the bi-Heyting algebra $\Lt(G)$, by formulas that do not depend
on~$G$.
\end{enumerate}
Consequently, the classes of bounded distributive lattices, in the language
$\{\wedge,\vee\}$ and in the language $\{\wedge,\vee,0,1\}$, of Heyting
algebras, of co-Heyting algebras and of bi-Heyting algebras are
HKSS-complete, and the classes of Heyting algebras, of co-Heyting algebras
and of bi-Heyting algebras are universal for effective bi-interpretability.
\end{theorem}

Theorem~\ref{thm:heyting} is proved in Section~\ref{sec:heyting}; for
co-Heyting algebras we use the order duals of the algebras $\Lh(G)$. It
answers Bazhenov's question positively, in the usual language of Heyting
algebras, and gives the same answer for co-Heyting algebras, bi-Heyting
algebras and bounded distributive lattices. By
Theorem~\ref{thm:ebi}(iii), the class of bounded distributive lattices in the
language $\{\wedge,\vee\}$ is not universal for effective bi-interpretability.
The restricted version of the question is answered by part (i) of the
following corollary, and the spectral form by Corollary~\ref{cor:spectra}.

\begin{corollary}\label{cor:heyting}
Let $K$ be the class of bounded distributive lattices, in the language
$\{\wedge,\vee\}$ or in the language $\{\wedge,\vee,0,1\}$, or the class of
Heyting algebras, of co-Heyting algebras or of bi-Heyting algebras.
\begin{enumerate}
\item For every computable structure $\cA$ there is a computable $\cB\in K$
such that $\dim_{\dd}(\cB)=\dim_{\dd}(\cA)$ for every Turing degree $\dd$,
and such that, for every computable ordinal $\alpha\ge1$, $\cB$ is
relatively $\Delta^0_\alpha$-categorical if and only if $\cA$ is. In
particular, $\cA$ and $\cB$ have the same categoricity spectrum.
\item $K$ has computable members with each of the properties
\textup{(i)--(iii)} of Corollary~\ref{cor:turetsky}, and, for every
computable successor ordinal $\alpha$ and every $n\ge1$, a computable member
of $\Delta^0_\alpha$-dimension $n$.
\item For every $k\ge1$, the index set of the computable members of $K$ of
computable dimension at most $k$ is $\Pi^1_1$-complete under many-one
reductions.
\end{enumerate}
\end{corollary}

By Theorem~\ref{thm:main}, part (i) also holds for the class of
distributive lattices in which every interval is finite. So every
categoricity spectrum of a computable structure is the categoricity spectrum
of a computable Heyting algebra, which answers the restricted question
above, and the same holds in each of the other classes. Part (ii) extends
Bazhenov's result for $\alpha\ge4$ \cite{Baz17}, which also covers Heyting
algebras, to all computable successor ordinals. The infinite members of $K$
cannot have all their intervals finite, since a bounded lattice in which
every interval is finite is the interval $[0,1]$, and so is finite.

The degree-spectrum clause of HKSS-completeness concerns nontrivial graphs.
With Theorem~\ref{thm:graphs} and Lemma~\ref{lem:ebi}(i), our codings realize
the degree spectrum of every nontrivial structure, in any computable
language; and a trivial structure in a finite language has only computable
copies. This gives the following, which is proved in
Section~\ref{sec:heyting}.

\begin{corollary}\label{cor:spectra}
Let $K$ be the class of distributive lattices in which every interval is
finite, or one of the classes in Corollary~\ref{cor:heyting}, and let $\cA$
be a countable structure that is nontrivial or whose language is finite. Then
there is $\cB\in K$ with $\DgSp(\cB)=\DgSp(\cA)$. If $\cA$ is trivial, and so
its language is finite, then $\DgSp(\cA)=\{\mathbf 0\}$, and $\cB$ can be
chosen with two elements.
\end{corollary}

So every degree spectrum of a structure in a finite language is the degree
spectrum of a distributive lattice and of a Heyting algebra, and the same
holds in each of the other classes. This also answers positively the
spectral question for distributive lattices listed as open by Kalimullin,
Selivanov and Frolov \cite[Sections~2.1 and 4.3]{KSF}, and the analogous
question for Heyting algebras, for every structure they consider. In \cite{KSF}
structures are countably infinite, and the spectrum of a structure is the set
of degrees $\dd$ such that it has a $\dd$-computable copy, a set that is
closed upwards by definition. In this sense, by Theorem~\ref{thm:graphs},
Lemma~\ref{lem:ebi}(i) and Propositions~\ref{prop:transfer}(i)
and~\ref{prop:heycopies}, every countably infinite structure $\cA$ with
universe $\omega$, in any computable language and whether or not it is
trivial, has the same spectrum as the infinite lattices $L(G_{\cA})$,
$\Lh(G_{\cA})$ and $\Lt(G_{\cA})$. For the degree spectrum of \cite{HKSS}
used in this paper, trivial structures behave differently
(Remark~\ref{rem:spectra}). Every infinite distributive lattice
is nontrivial, so its degree spectrum is closed upwards; hence the degree
spectrum $\{\mathbf 0\}$, for instance that of the infinite pure set, is the
degree spectrum of a member of $K$ only if finite members, such as the
two-element chain, are admitted. And a trivial structure in an infinite
language can have degree spectrum $\{\dd\}$
with $\dd\ne\mathbf 0$, which is not the degree spectrum of any structure in
a finite language; so, for this notion of degree spectrum and with infinite
languages included, no class of structures in a finite language, graphs
included, realizes every degree spectrum.

Each of the lattices $L(G)$, $\Lh(G)$ and $\Lt(G)$ interprets the standard
model of arithmetic without parameters, so for a computable graph $G$ its
theory, and the complete diagram of each of its computable copies, have
degree $\mathbf 0^{(\omega)}$ (Proposition~\ref{prop:arithmetic}). In
particular none of these structures has a decidable copy, and the coding
cannot be used to transfer results about decidable copies.

\subsection{Obstructions and the ideas of the proofs}\label{sec:intro-ideas}

Three obstructions had to be met. First, the lattices that make lattices
HKSS-complete \cite[Section~3.3]{HKSS} are not distributive
\cite[Section~4.3]{KSF}. Second, linear orders and Boolean algebras are
distributive lattices whose computable dimension is always $1$ or $\omega$.
More generally, Montalb\'an showed that a class that realizes only countably
many existential types, a \emph{$\Sigma$-small} class
\cite[Definition~1.1]{Mon}, is not HKSS-complete, because of the degree
spectra it can realize \cite[Section~4.3]{Mon}, and not universal for
effective bi-interpretability \cite[Section~5.2]{Mon}; the generalized
Boolean algebras, the distributive lattices with a least element in which
every interval is a Boolean algebra, form such a class
\cite[Section~3.1]{Mon}. In our lattices the intervals $[a,m]$ and $[m,b]$ at
a certain element $m$ are Boolean, and the graph is coded in the elements
incomparable with $m$; for the bounded lattices $\Lh(G)$ the two Boolean
intervals $[0,m]$ and $[m,1]$ do not determine the computable dimension
(Remark~\ref{rem:parts}). Third, distributive lattices are locally finite,
and by Birkhoff's theorem \cite{Bir} every finitely generated sublattice is
isomorphic to the lattice of down-sets of a finite poset. So an existential formula
without parameters can only say that certain finite distributive lattices
embed around an element. Such formulas cannot single out $m$ in $L(G)$
(Remark~\ref{rem:noexist}), and in a lattice with automorphisms of
arbitrarily large prime orders they cannot define a nonempty antichain
(Lemma~\ref{lem:cubes}). So our decoding of the graph from a copy of the
lattice uses an element given from outside: $m$, which is first-order
definable and fixed by all isomorphisms, and whose position the proof of
Theorem~\ref{thm:main} takes as given, separately for each copy.
Theorem~\ref{thm:ebi}(iii) shows that in the language $\{\wedge,\vee\}$ this
cannot be avoided for effective bi-interpretability.

The coding works as follows. Given a countably infinite graph $G$, let $H$
be the graph obtained from the complete graph on the vertices of $G$ by
subdividing each edge once if it is an edge of $G$ and twice otherwise, a
device similar to the connectors of two sizes in Montalb\'an's proof that
every structure is effectively bi-interpretable with a graph
\cite[proof of Theorem~VI.27]{MonB}. In $H$ the vertices of $G$ have
infinite degree and all other vertices have degree $2$, and two vertices of
$G$ are adjacent exactly when the unique path of length at most $3$ between
them has length $2$ (Lemma~\ref{lem:H}). The lattice $L(G)$ consists of the
pairs $(A,B)$ of finite sets of vertices and of edges of $H$ such that every
vertex in $A$ is incident with every edge in $B$, ordered by inclusion in the
first coordinate and by reverse inclusion in the second. The element
$m=(\emp,\emp)$ is the only element $u$ such that all intervals $[a,u]$ and
$[u,b]$ are Boolean (Lemma~\ref{lem:point}). The elements above $m$ form the
lattice of finite sets of vertices, those below $m$ the lattice of finite
sets of edges ordered by reverse inclusion, and the other elements record the
incidence relation. This resembles the finite distributive lattices that
Nies built from two Boolean algebras, one above the other, with additional
elements between them, to interpret bipartite graphs with parameters
\cite[proof of Theorem~4.8]{Nies}. Given $m$, the elements $(\{x\},\emp)$ and
$(\emp,\{y\})$ for vertices $x$ and edges $y$ of $H$ are existentially
definable, because two vertices of $H$ have at most one common edge and two
edges at most one common endpoint (Lemma~\ref{lem:sing}). From the atomic
diagram of an arbitrary copy of $L(G)$ and the position of $m$ in it one
computes a copy of $G$, searching for paths of both lengths, and an
isomorphism from its lattice onto the given copy, and one decides which
elements of the copy correspond to vertices of $G$
(Proposition~\ref{prop:recover}).

This gives functors from the copies of $G$ to the copies of
$L(G)$ and back, inverse to each other up to natural isomorphism, which are
computable except that the functor back uses the position of $m$ in each copy
(Proposition~\ref{prop:transfer}). Theorem~\ref{thm:main} follows, and the
corollaries follow with Theorem~\ref{thm:graphs}. When $m$ is named, the
functors need nothing from outside, and the theorem of Harrison-Trainor,
Melnikov, Miller and Montalb\'an gives Theorem~\ref{thm:ebi}(i). For (ii),
the lattice $\Lh(G)$ of pairs of finite or cofinite sets has an existential
definition of $m$ from the bounds (Lemma~\ref{lem:bounds}), and its elements
with a cofinite coordinate are found as complements in the Boolean intervals
$[m,1]$ and $[0,m]$. For (iii), an effective bi-interpretation with the pure
set would give an injective homomorphism from the group of permutations of
$\omega$ into the automorphism group of the lattice, and an orbit of tuples
would then give a nonempty antichain definable without parameters. For
Theorem~\ref{thm:heyting}, the implication of $\Lh(G)$ is given by a formula
whose first coordinate involves the set $X_F$ of vertices incident with all
edges in a set $F$ of edges; $X_F$ has at most two elements unless $F$ is
empty, so the implication is computable (Lemma~\ref{lem:ops}). In a copy of
the bounded lattice, $m$ is found from the bounds, and the decoding gives an
isomorphism from the canonical presentation onto the copy; so every copy of
the bounded lattice computes the implication, unlike in Turlington's example.
The pseudo-difference $p_v\dotminus m$ does not exist in $\Lh(G)$; in $\Lt(G)$ it
is $(\{v\},Y_v)$, where $Y_v$ is the infinite and coinfinite set of edges at
$v$. In $\Lt(G)$ the second coordinates range over the Boolean algebra
generated by the finite sets of edges and the sets $Y_v$, and the decoding
finds $(\emp,Y_v)$ as $m\wedge(p_v\dotminus m)$
(Proposition~\ref{prop:heycopies}).

We follow Soare \cite{Soa} for computability theory, Ash and Knight
\cite{AK} for computable structure theory, and Davey and Priestley
\cite{DP} for lattices. Lattices are in the language $\{\wedge,\vee\}$
unless bounds or another constant are named. Section~\ref{sec:prelim} fixes
the conventions and recalls effective bi-interpretations and computable
functors. Section~\ref{sec:lattice} defines $L(G)$, and
Section~\ref{sec:recover} recovers $G$ from a copy of $L(G)$ and proves
Theorem~\ref{thm:main} and its corollaries. Section~\ref{sec:heyting} treats
$\Lh(G)$ and $\Lt(G)$ and proves Theorem~\ref{thm:heyting} and its
corollaries, Section~\ref{sec:pure} proves Theorem~\ref{thm:ebi}, and
Section~\ref{sec:further} proves Proposition~\ref{prop:arithmetic}.

\section{Preliminaries}\label{sec:prelim}

\subsection{Copies, categoricity and spectra}\label{sec:copies}

Languages are computable and structures are countable. A \emph{copy} of a
structure $\cA$ is a structure isomorphic to $\cA$ with universe $\omega$, or,
if $\cA$ is finite, with universe a finite initial segment of $\omega$. The
atomic diagram $D(\cA)$ of a copy $\cA$ is the set of atomic sentences and
negations of atomic sentences, with constants for the elements of $\cA$,
that are true in $\cA$. Sentences are G\"odel-numbered, so
$D(\cA)\subseteq\omega$ \cite[Section~0.2]{AK}. A copy is \emph{computable}
if its atomic diagram is computable, and a structure is \emph{computably
presentable} if it has a computable copy. A set $X$ \emph{computes a copy} of
$\cA$ if $D(\cB)\le_T X$ for some copy $\cB$ of $\cA$. Replacing every
function symbol by a relation symbol for its graph changes the atomic diagram
of a copy only up to uniform Turing equivalence, and it changes none of the
notions below except the index sets, which are defined for a fixed language
and which we always take in the original language; so we may treat
structures as relational where convenient.

For a set $X$ and a computable ordinal $\alpha\ge1$, a set or function is
$\Delta^0_\alpha(X)$ if it is computable in $X^{(n)}$ when $\alpha=n+1<\omega$,
and computable in $H(a)(X)$, where $a\in\mathcal O$ is a notation for
$\alpha$, when $\alpha\ge\omega$ \cite[Sections~5.1 and 5.4]{AK}; by the
relativized form of \cite[Corollary~5.5]{AK}, the degree of $H(a)(X)$ does
not depend on the notation $a$. It is
$\Delta^0_\alpha$ if it is $\Delta^0_\alpha(\emp)$, and hyperarithmetical if
it is $\Delta^0_\alpha$ for some computable ordinal $\alpha$. We use two
properties of this convention: if $Y\le_T X$, then every $\Delta^0_\alpha(Y)$
function is $\Delta^0_\alpha(X)$, since $H(a)(Y)\le_T H(a)(X)$ by effective
transfinite recursion on $a$; and, since $X$ is computable in $X^{(n)}$ and in
$H(a)(X)$, the $\Delta^0_\alpha(X)$ functions are closed under composition and
contain every function computable in $X\oplus f$ for a $\Delta^0_\alpha(X)$
function $f$.

A computable structure $\cA$ is \emph{relatively
$\Delta^0_\alpha$-categorical} if for every copy $\cB$ of $\cA$ there is an
isomorphism from $\cA$ onto $\cB$ that is $\Delta^0_\alpha(D(\cB))$
\cite[p.~175]{AK}; the isomorphism may depend on $\cB$. If $\cA$ is
relatively $\Delta^0_\alpha$-categorical, so is every computable copy $\cA'$
of $\cA$: compose a $\Delta^0_\alpha$ isomorphism $\cA'\to\cA$ with the
isomorphisms given for $\cA$. For a Turing degree $\dd$, the
\emph{$\dd$-computable dimension} $\dim_{\dd}(\cA)$ of a computably
presentable structure $\cA$ is the number of computable copies of $\cA$ up
to $\dd$-computable isomorphism \cite[Definition~1.2]{HKSS}. For
$\dd=\mathbf 0$ this is the \emph{computable dimension} of Goncharov
\cite[Section~12.6]{AK}, and $\cA$ is \emph{computably categorical} if its
computable dimension is $1$. For a computable ordinal $\alpha\ge1$, the
\emph{$\Delta^0_\alpha$-dimension} of $\cA$ is the number of computable
copies of $\cA$ up to $\Delta^0_\alpha$ isomorphism. It equals
$\dim_{\dd}(\cA)$ for the degree $\dd$ of $\emp^{(\alpha-1)}$ if
$\alpha<\omega$, and of $H(a)$, for a notation $a$ of $\alpha$, if
$\alpha\ge\omega$. We use the Scott rank of \cite[Section~1]{Tur}, which is the
rank $SR$ of \cite[Section~6.7]{AK}; the proofs use it only through the
following criterion: a computable
structure has computable Scott rank if and only if it is relatively
$\Delta^0_\alpha$-categorical for some computable ordinal $\alpha$
\cite[Proposition~1]{Tur}.

The \emph{degree spectrum} of $\cA$ is
$\DgSp(\cA)=\{\deg_T D(\cB):\cB\text{ a copy of }\cA\}$
\cite[Definition~1.17]{HKSS}. A structure $\cA$ is \emph{trivial} if there
is a finite set $F\subseteq\cA$ such that every permutation of $\cA$ that
fixes $F$ pointwise is an automorphism, and \emph{nontrivial} otherwise
\cite[Definition~1.18]{HKSS}. By a theorem of Knight
\cite[Theorem~1.19]{HKSS}, the degree spectrum of a nontrivial structure is
closed upwards. Hence, if $\cA$ is nontrivial, $\DgSp(\cA)$ is the set of
degrees of the sets that compute a copy of $\cA$. For a computable structure
$\cA$ and a relation $S\subseteq\cA^r$, the \emph{degree spectrum of $S$} is
\[
 \DgSp_{\cA}(S)=\{\deg_T f[S]:f\text{ an isomorphism from }\cA\text{ onto a
 computable structure}\},
\]
where $f[S]=\{(f(a_1),\dots,f(a_r)):(a_1,\dots,a_r)\in S\}$
\cite[Definition~1.7]{HKSS}, and $S$ is \emph{intrinsically c.e.} if $f[S]$
is c.e.\ for every such $f$ \cite[Definition~1.6]{HKSS}. These notions go
back to Harizanov and to Ash and Nerode; see \cite[Chapter~11]{AK}.

Hirschfeldt, Khoussainov, Shore and Slinko \cite[Definition~1.21]{HKSS} call
a class $K$ of structures \emph{complete with respect to degree spectra of
nontrivial structures, effective dimensions, expansion by constants, and
degree spectra of relations} if for every nontrivial countable graph $G$
there is a nontrivial $\cA\in K$ such that the following hold.
\begin{enumerate}[label=\textup{(\arabic*)}]
\item $\DgSp(\cA)=\DgSp(G)$.
\item If $G$ is computably presentable (and so, by (1), is $\cA$), then,
identifying $G$ and $\cA$ with computable copies:
\begin{enumerate}[label=\textup{(\alph*)},leftmargin=2em]
\item $\dim_{\dd}(\cA)=\dim_{\dd}(G)$ for every Turing degree $\dd$;
\item for every $x\in G$ there is $a\in\cA$ such that $(\cA,a)$ and $(G,x)$
have the same computable dimension;
\item for every $S\subseteq G$ there is $U\subseteq\cA$ such that
$\DgSp_{\cA}(U)=\DgSp_G(S)$, and $U$ is intrinsically c.e.\ if $S$ is.
\end{enumerate}
\end{enumerate}
They state the definition for the class of models of a theory. Montalb\'an
\cite[Definition~4.6]{Mon} calls such a class \emph{HKSS-complete}, stating
the definition for all nontrivial structures in a computable language in
place of graphs; we use the version above, and Bazhenov, Frolov, Kalimullin
and Melnikov \cite[Section~1]{BFKM} use the same name. In \cite{HKSS} a
graph is a directed graph, that is, a structure with one binary relation
(see \cite[Section~2]{HKSS}). Everywhere else in this paper, graphs are
\emph{simple}: the edge relation is symmetric and irreflexive. By
\cite[Theorem~1.22]{HKSS}, the class of simple graphs is HKSS-complete.

Let $(\varphi_e)_{e\in\omega}$ be a standard numbering of the partial
computable functions. For a class $K$ of structures in a computable
language, closed under isomorphism, the \emph{index set} of $K$ is the set of
$e$ such that $\varphi_e$ is total and is the characteristic function of the
atomic diagram of a copy of a member of $K$.

We use disjoint unions as follows. Let $\cA_1,\dots,\cA_k$ be computable
structures in pairwise disjoint relational languages, at least one of them
infinite, and let $\cA$ be a computable copy of their disjoint union, in the
language with the symbols of all $\cA_i$ and unary predicates
$P_1,\dots,P_k$, where $P_i$ holds of the elements of $\cA_i$ and the
relations of $\cA_i$ hold only of tuples from $P_i$. Listing $P_i^{\cB}$ in
increasing order turns a copy $\cB$ of $\cA$ into copies $\cB_i$ of the
$\cA_i$, computable in $D(\cB)$; conversely, copies $\cC_i$ of the $\cA_i$ are
combined, on a computable partition of $\omega$, into a copy $\cB$ of $\cA$
with $\cB_i=\cC_i$, computable in $D(\cC_1)\oplus\dots\oplus D(\cC_k)$. A map
from a copy $\cB$ onto a copy $\cB'$ of $\cA$ is an isomorphism if and only
if it maps each $P_i^{\cB}$ onto $P_i^{\cB'}$ and the induced maps
$\cB_i\to\cB'_i$ are isomorphisms; for computable copies it is
$\dd$-computable if and only if each induced map is. So
$[\cB]\mapsto([\cB_1],\dots,[\cB_k])$ is a bijection from the computable
copies of $\cA$ modulo $\dd$-computable isomorphism onto the product of the
corresponding sets for the $\cA_i$, and
\begin{equation}\label{eq:union}
 \dim_{\dd}(\cA)=\prod_{i=1}^k\dim_{\dd}(\cA_i)\quad\text{for every Turing
 degree }\dd,
\end{equation}
where a product with a factor $\omega$ is $\omega$. And if $\cA$ is
relatively $\Delta^0_\alpha$-categorical, so is each $\cA_i$: given a copy
$\cC$ of $\cA_i$, combine it with computable copies of the other $\cA_j$
into a copy $\cB$ of $\cA$ with $\cB_i=\cC$ and $D(\cB)\le_T D(\cC)$; a
$\Delta^0_\alpha(D(\cB))$ isomorphism from $\cA$ onto $\cB$ induces a
$\Delta^0_\alpha(D(\cC))$ isomorphism from the computable copy of $\cA_i$
obtained from $\cA$ onto $\cC$, so that copy, and hence $\cA_i$, is
relatively $\Delta^0_\alpha$-categorical.

\subsection{Effective interpretations and computable functors}\label{sec:interp}

We use effective interpretations in the form given by Harrison-Trainor,
Melnikov, Miller and Montalb\'an \cite[Definitions~1--3]{HTMM}, in which the
domain of an interpretation is $\del$-definable. In Montalb\'an's definition
\cite[Definitions~5.1 and 5.2]{Mon} the domain need only be $\sig$-definable;
Harrison-Trainor, Melnikov, Miller and Montalb\'an note that the two
definitions of an effective interpretation are equivalent \cite[the footnote
to Definition~2]{HTMM}. We do not use this: the interpretations in this paper
have $\del$-definable domains, and the proof of Theorem~\ref{thm:ebi}(iii)
uses only that the domains are $\sig$-definable, so Theorem~\ref{thm:ebi}
holds for both definitions. A $\sig$
formula is a computably enumerable disjunction of finitary existential
formulas. A relation $R$ on $\cA^{<\omega}$ is \emph{$\sig$-definable} in
$\cA$ if there is a computable sequence of $\sig$ formulas without
parameters whose $n$-th member defines $R\cap\cA^n$, and
\emph{$\del$-definable} if $R$ and its complement are $\sig$-definable. These
are the relations that are uniformly relatively intrinsically c.e.,
respectively computable \cite[Definition~1 and the discussion following
it]{HTMM}.

An \emph{effective interpretation} of a structure $\cB$ in $\cA$ consists of
a set $\Dom\subseteq\cA^{<\omega}$, an equivalence relation $\sim$ on
$\Dom$, and relations on $\Dom$ interpreting the relation symbols of $\cB$
and the graphs of its function symbols, where a constant is a nullary function
symbol whose graph is a one-element set, all $\del$-definable in $\cA$
without parameters and uniformly in the symbols (in particular, $\Dom$ and its
complement are $\sig$-definable), together with a map
$f\colon\Dom\to\cB$ that induces an isomorphism from the quotient structure
onto $\cB$ \cite[Definition~2]{HTMM}. Constants of the language of $\cA$ may
occur in the formulas; they belong to the language and are not parameters.
The structures $\cA$ and $\cB$ are \emph{effectively bi-interpretable} if
each is effectively interpreted in the other and each of the two composition
isomorphisms, from the copy of $\cA$ interpreted in the copy of $\cB$
interpreted in $\cA$ onto $\cA$, and from the analogous copy of $\cB$ onto
$\cB$, has a graph that is $\del$-definable in $\cA$, respectively $\cB$,
without parameters \cite[Definition~3]{HTMM}, \cite[Definition~5.2]{Mon}.
Here a tuple of tuples is coded by the tuples whose length codes the lengths
of its parts and whose initial entries list the parts; tuples that code the
same tuple of tuples are identified. These notions do not change if function and
constant symbols are replaced by relation symbols for their graphs: an atomic
formula with terms, and its negation, are equivalent to existential formulas
about the graphs, by naming the values of the subterms, and conversely an
atomic formula about a graph is an atomic formula of the original language.

Following Montalb\'an \cite[Definition~5.4]{Mon}, we call a class $K$ of
structures \emph{universal for effective bi-interpretability} if for every
computable language $\tau$ there are formulas, depending only on $\tau$,
which for every $\tau$-structure $\cA$ with universe $\omega$ define an
effective interpretation in $\cA$ of a structure $\cB_{\cA}\in K$ and an
effective bi-interpretation between $\cA$ and $\cB_{\cA}$. Montalb\'an calls
such a class \emph{on top} for effective bi-interpretability, and
\cite[Section~1]{HTMM} uses both names. Montalb\'an's definition concerns all
countable structures, finite ones included \cite[Section~1]{Mon}; as in the
framework of \cite[Section~1]{HTMM}, whose classes consist of structures with
universe $\omega$, we consider only structures with universe $\omega$, and
universality for effective bi-interpretability is meant in this sense. For
Theorem~\ref{thm:ebi}(iii) this makes no difference, since the infinite pure
set has universe $\omega$.

For a countably infinite structure $\cA$, let $\Iso(\cA)$ be the class of
copies of $\cA$, regarded as a category whose morphisms are the isomorphisms
between copies. A functor $F\colon\Iso(\cA)\to\Iso(\cB)$ is
\emph{computable} if there are Turing functionals $\Phi$ and $\Phi_*$ such
that $\Phi^{D(\cA')}=D(F(\cA'))$ for every copy $\cA'$ of $\cA$, and
$\Phi_*^{D(\cA')\oplus f\oplus D(\cA'')}=F(f)$ for every isomorphism
$f\colon\cA'\to\cA''$ between copies \cite[Definition~4]{HTMM}. The
structures $\cA$ and $\cB$ are \emph{computably bi-transformable}
\cite[Definition~8]{HTMM} if there are computable functors
$F\colon\Iso(\cA)\to\Iso(\cB)$ and $E\colon\Iso(\cB)\to\Iso(\cA)$ and Turing
functionals $\Lambda$ and $\Lambda'$ with the following properties
\cite[Definition~6 and the paragraph before Definition~8]{HTMM}: for all
copies $\cA'$ of $\cA$ and $\cB'$ of $\cB$, $\Lambda^{D(\cA')}$ is an
isomorphism from $\cA'$ onto $E(F(\cA'))$ and $\Lambda'^{D(\cB')}$ is an
isomorphism from $\cB'$ onto $F(E(\cB'))$; these isomorphisms are natural,
that is, $E(F(f))\circ\Lambda^{D(\cA')}=\Lambda^{D(\cA'')}\circ f$ for every
isomorphism $f\colon\cA'\to\cA''$, and
$F(E(h))\circ\Lambda'^{D(\cB')}=\Lambda'^{D(\cB'')}\circ h$ for every
isomorphism $h\colon\cB'\to\cB''$; and
\begin{equation}\label{eq:coherence}
 F\bigl(\Lambda^{D(\cA')}\bigr)=\Lambda'^{D(F(\cA'))},\qquad
 E\bigl(\Lambda'^{D(\cB')}\bigr)=\Lambda^{D(E(\cB'))}.
\end{equation}
By \cite[Theorem~9]{HTMM}, two countably infinite structures are effectively
bi-interpretable if and only if they are computably bi-transformable. This
equivalence is uniform \cite[Definitions~10 and 11 and Theorem~12]{HTMM}.
Harrison-Trainor, Melnikov, Miller and Montalb\'an state Theorems~9 and 12 for
all countable structures. Their proof uses \cite[Proposition~23]{HTMM},
which is stated for computable structures; its proof uses the structures only
through relations that are uniformly relatively intrinsically computable
\cite[Definition~1]{HTMM} and through their invariance under automorphisms,
and it applies without change to all countable structures; Harrison-Trainor,
Melnikov, Miller and Montalb\'an themselves apply it, in the proof of
Theorem~9, to an arbitrary copy $\tilde\cA$ of $\cA$ and to $F(\tilde\cA)$.
The uniform form that we use is the following. Let $\cC$ and $\cD$ be classes of structures with universe $\omega$,
closed under isomorphism, and suppose that there are a subclass $\cD'$ of
$\cD$, closed under isomorphism, and functors $F$ from $\cC$ to $\cD'$ and
$E$ from $\cD'$ to $\cC$, with morphisms the isomorphisms, together with
$\Lambda$ and $\Lambda'$, all given by the same Turing functionals for all
members of $\cC$ and $\cD'$ and with the properties above. Then there are
formulas, which do not depend on the structure, that define for every
$\cA\in\cC$ an effective interpretation in $\cA$ of a structure in $\cD$ and
an effective bi-interpretation between the two. The proof of
\cite[Theorem~12]{HTMM} is that of \cite[Theorem~9]{HTMM}, carried out
uniformly; in it the interpretation in $\cA$ is obtained from the functor $F$,
and the structure it interprets is isomorphic to $F(\cA)$ (see
\cite[Propositions~7 and 14]{HTMM}).

The following lemma collects what we use about the transfer of properties
along such functors. It does not need naturality or \eqref{eq:coherence}, and
the computations need not be uniform; in particular, for each copy they may
use finitely many additional numbers.

\begin{lemma}\label{lem:ebi}
Let $\cA$ and $\cB$ be countably infinite structures. Suppose that there are
functors $F\colon\Iso(\cA)\to\Iso(\cB)$ and $E\colon\Iso(\cB)\to\Iso(\cA)$,
and isomorphisms $\lambda_{\cA'}\colon\cA'\to E(F(\cA'))$ and
$\lambda'_{\cB'}\colon\cB'\to F(E(\cB'))$ for all copies $\cA'$ of $\cA$ and
$\cB'$ of $\cB$, such that $D(F(\cA'))$ and $\lambda_{\cA'}$ are computable
in $D(\cA')$, $F(f)$ is computable in $D(\cA')\oplus f\oplus D(\cA'')$ for
every isomorphism $f\colon\cA'\to\cA''$ between copies, and the same holds
for $E$ and $\lambda'$. This is the case if $\cA$ and $\cB$ are effectively
bi-interpretable.
\begin{enumerate}
\item A set computes a copy of $\cA$ if and only if it computes a copy of
$\cB$.
\item If $\cA$ is computably presentable, then
$\dim_{\dd}(\cA)=\dim_{\dd}(\cB)$ for every Turing degree $\dd$.
\item If $\cA$ is computably presentable, then for every computable ordinal
$\alpha\ge1$, the computable copies of $\cA$ are relatively
$\Delta^0_\alpha$-categorical if and only if those of $\cB$ are.
\end{enumerate}
\end{lemma}
\begin{proof}
If $\cA$ and $\cB$ are effectively bi-interpretable, they are computably
bi-transformable by \cite[Theorem~9]{HTMM}, and the functors $F$ and $E$ and
the maps $\lambda_{\cA'}=\Lambda^{D(\cA')}$ and
$\lambda'_{\cB'}=\Lambda'^{D(\cB')}$ of Section~\ref{sec:interp} have the
stated properties.

(i) holds since $D(F(\cA'))\le_T D(\cA')$ and $D(E(\cB'))\le_T D(\cB')$.

(ii) Consider $[\cA']\mapsto[F(\cA')]$ on the computable copies modulo
$\dd$-computable isomorphism. It is well defined, since $F(f)$ is
$\dd$-computable when $f$ is. It is onto, since every computable copy $\cB'$
of $\cB$ is computably isomorphic to $F(E(\cB'))$ via $\lambda'_{\cB'}$, and
$E(\cB')$ is a computable copy of $\cA$. It is one-to-one: if
$g\colon F(\cA')\to F(\cA'')$ is $\dd$-computable, then so is
$\lambda_{\cA''}^{-1}\circ E(g)\circ\lambda_{\cA'}\colon\cA'\to\cA''$.

(iii) Let $\cA^\circ$ be a computable copy of $\cA$; then $\cB^\circ=F(\cA^\circ)$
is a computable copy of $\cB$. Suppose that $\cA^\circ$ is relatively
$\Delta^0_\alpha$-categorical, and let $\cB'$ be a copy of $\cB$. Then
$E(\cB^\circ)$ is a computable copy of $\cA$ and $E(\cB')$ is a copy of $\cA$
with $D(E(\cB'))\le_T D(\cB')$. By Section~\ref{sec:copies} there is an
isomorphism $h\colon E(\cB^\circ)\to E(\cB')$ that is
$\Delta^0_\alpha(D(\cB'))$. Then
$\lambda'^{-1}_{\cB'}\circ F(h)\circ\lambda'_{\cB^\circ}$ is an isomorphism
from $\cB^\circ$ onto $\cB'$ that is $\Delta^0_\alpha(D(\cB'))$. Conversely,
suppose that $\cB^\circ$ is relatively $\Delta^0_\alpha$-categorical, and let
$\cA'$ be a copy of $\cA$. Then $D(F(\cA'))\le_T D(\cA')$, so there is an
isomorphism $k\colon\cB^\circ\to F(\cA')$ that is $\Delta^0_\alpha(D(\cA'))$,
and $\lambda_{\cA'}^{-1}\circ E(k)\circ\lambda_{\cA^\circ}\colon\cA^\circ\to\cA'$
is $\Delta^0_\alpha(D(\cA'))$.
\end{proof}

\begin{lemma}\label{lem:trans}
If $\cA$ and $\cB$ are effectively bi-interpretable, and so are $\cB$ and
$\cC$, then $\cA$ and $\cC$ are effectively bi-interpretable. The formulas of
the new bi-interpretation depend only on the formulas of the two given ones.
\end{lemma}
\begin{proof}
Let $\Gamma$ be the given interpretation of $\cB$ in $\cA$. A relation that
is $\sig$-definable without parameters in the interpreted copy
$\Gamma(\cA)$ of $\cB$ is, as a relation on tuples from $\Dom_\Gamma$,
$\sig$-definable in $\cA$ without parameters: replace every quantifier over
$\Gamma(\cA)$ by a quantifier over $\Dom_\Gamma$, which is an effective
disjunction over the lengths of the tuples, and replace every atomic and
every negated atomic formula of the language of $\cB$, equality included, by
a $\sig$ definition of the corresponding $\del$ relation or of its
complement. Hence substituting $\Gamma$ into the interpretation of $\cC$ in
$\cB$ gives an effective interpretation of $\cC$ in $\cA$ (the formulas of the
bi-interpretation of $\cB$ and $\cC$ define one in every structure isomorphic
to $\cB$, in particular in $\Gamma(\cA)$), and in the same
way the two interpretations in the other direction give one of $\cA$ in
$\cC$. The composition isomorphism for $\cA$ is the composition isomorphism
of the bi-interpretation of $\cA$ and $\cB$, preceded by the map that the
interpretation of $\cA$ in $\cB$ induces from the composition isomorphism of
the bi-interpretation of $\cB$ and $\cC$, taken in the copy $\Gamma(\cA)$ of
$\cB$. Both maps are $\del$-definable in $\cA$ without parameters, by the
substitution just described. So the graph of their composite is
$\sig$-definable, by quantifying existentially over the intermediate value.
Its complement is $\sig$-definable as well: the composite is a total function
on its domain, which is $\del$-definable, so a pair is outside the graph if and
only if its first entry is outside the domain or the graph contains a pair
with the same first entry and a different second entry. Hence the composition
isomorphism for $\cA$ is $\del$-definable without parameters. The argument for $\cC$ is symmetric, and all formulas obtained depend
only on the given ones.
\end{proof}

\begin{theorem}[Montalb\'an]\label{thm:graphs}
For every computable language $\tau$ there are formulas, depending only on
$\tau$, which for every $\tau$-structure $\cA$ with universe $\omega$ define
an effective interpretation in $\cA$ of an infinite simple graph $G_{\cA}$
and an effective bi-interpretation between $\cA$ and $G_{\cA}$
\cite[Section~5.2]{Mon}, \cite[Theorem~VI.27]{MonB}.
\end{theorem}

Montalb\'an \cite[Section~5.2]{Mon} states that undirected graphs are
universal for effective bi-interpretability, using the interpretations of
\cite{HKSS}; see also \cite[Section~1]{HTMM}. We also need that $G_{\cA}$ is
infinite, which does not follow from effective bi-interpretability alone, so
we take $G_{\cA}$ from Montalb\'an's proof of \cite[Theorem~VI.27]{MonB}.
Montalb\'an sketches this proof, and we use only the features of his
construction described below.
Montalb\'an's interpretations \cite[Definition~VI.21]{MonB} have domains
contained in $\omega\times\cA^{<\omega}$ (in the proof of
\cite[Theorem~VI.27]{MonB}, in $\omega\times\omega\times\cA^{<\omega}$, which
reduces to this by coding pairs of numbers). Replacing a pair $(n,\bar a)$ by the
tuples whose length codes the pair $(n,|\bar a|)$ and whose first $|\bar a|$
entries are $\bar a$, and letting two such tuples be equivalent when the pairs they code are
equivalent, turns them into interpretations in the sense of
Section~\ref{sec:interp}, by formulas that depend only on the given ones
\cite[Remark~II.27]{MonB}. That
proof assumes that $\tau$ is relational, which we may assume by
Section~\ref{sec:interp}, and it does not treat relation symbols of arity $0$.
A relation symbol $R$ of arity $0$ may be replaced by a unary relation symbol
$R'$ that holds of every element if $R$ is true and of no element otherwise:
the two structures are effectively bi-interpretable on the same universe, with
the identity as both composition isomorphisms, since $R'(x)$ is equivalent to
$R\wedge x=x$, and $R$ and $\neg R$ to $\exists x\,R'(x)$ and
$\exists x\,\neg R'(x)$. By Lemma~\ref{lem:trans} we may therefore also assume
that $\tau$ has no relation symbols of arity $0$. The proof first gives an effective
bi-interpretation of $\cA$ with a structure $\cA_E$ with a unary relation
$U$ and a symmetric irreflexive binary relation $E$ (the edges of the
configurations of \cite[Figure~VI.1]{MonB} join distinct elements, also when a
tuple repeats an entry), in which $\cA$ is interpreted on
$U^{\cA_E}$. It then gives an effective bi-interpretation of $\cA_E$ with
the graph $G_{\cA}$ obtained from a set $G_0$ of vertices, one for each
element of $\cA_E$, by attaching to each vertex of $G_0$ a flag of one of
two kinds, according to whether the corresponding element is in $U$, and by
joining any two distinct vertices of $G_0$ by a path of length $2$ or $3$
through new vertices, different for different pairs (a $2$-connector or a $3$-connector), according to
whether the corresponding elements are $E$-related
\cite[proof of Theorem~VI.27 and Figure~VI.2]{MonB}. The flags of
\cite[Figure~VI.2]{MonB} are finite undirected graphs without loops, each
joined to its vertex of $G_0$ by an edge. So $G_{\cA}$ is a
simple graph, and it is infinite, since $G_0$ is in bijection with the
universe of $\cA_E$, which contains $U^{\cA_E}$, a set in bijection with the
universe of $\cA$. The formulas of both steps depend only on $\tau$
\cite[Theorem~VI.27]{MonB}, and by Lemma~\ref{lem:trans} so do those of the
composite. If $\cA$ is computable, then the $\del$ relations of the
interpretation of $G_{\cA}$ in $\cA$ are computable, uniformly in an index for
$D(\cA)$, so a computable copy of $G_{\cA}$ can be found uniformly from such
an index.

\section{The lattice of a graph}\label{sec:lattice}

Throughout this section $G$ is a countably infinite graph with vertex set
$V(G)$, and we write $G(v,w)$ if $v$ and $w$ are adjacent.

Let $H$ be the graph obtained from the complete graph on $V(G)$ by
subdividing every edge $vw$ once if $G(v,w)$ and twice if $\neg G(v,w)$.
Thus any two distinct vertices $v,w$ of $G$ are joined in $H$ by a path
$P(v,w)$, of length $2$ if $G(v,w)$ and of length $3$ otherwise; these paths
have no inner vertices in common, and $H$ has no other vertices or edges. The
vertices of $G$ are the \emph{original} vertices of $H$, and the other
vertices are \emph{internal}. For distinct $v,w\in V(G)$ let $t(v,w)$ be the
vertex of $P(v,w)$ adjacent to $v$, and let $e(v,w)$ be the edge between $v$
and $t(v,w)$. If $\neg G(v,w)$, let $e'(v,w)=e'(w,v)$ be the edge between
$t(v,w)$ and $t(w,v)$. Then
\begin{align*}
 t(v,w)=t(v',w')&\iff (v,w)=(v',w')\text{ or }\bigl((v,w)=(w',v')\text{ and }
 G(v,w)\bigr),\\
 e(v,w)=e(v',w')&\iff (v,w)=(v',w'),\\
 e'(v,w)=e'(v',w')&\iff \{v,w\}=\{v',w'\}.
\end{align*}
Every edge of $H$ is of the form $e(v,w)$ or $e'(v,w)$, but not both; the
endpoints of $e(v,w)$ are $v$ and $t(v,w)$, and those of $e'(v,w)$ are
$t(v,w)$ and $t(w,v)$. Let $X$ and $Y$ be the sets of vertices and of edges of
$H$, and let $I\subseteq X\times Y$ be the incidence relation:
$(x,y)\in I$ if $x$ is an endpoint of $y$.

\begin{lemma}\label{lem:H}
\begin{enumerate}
\item Every original vertex has infinite degree in $H$, and every internal
vertex has degree $2$.
\item Every edge has two endpoints. Two distinct vertices have at most one
common edge, and two distinct edges have at most one common endpoint.
\item For every $x\in X$ there are infinitely many $y\in Y$ with
$(x,y)\notin I$, and there are two edges without a common endpoint.
\item For distinct $v,w\in V(G)$, the path $P(v,w)$ is the only path from
$v$ to $w$ in $H$ of length at most $3$.
\end{enumerate}
\end{lemma}
\begin{proof}
(i) holds since $G$ is infinite and every internal vertex is an inner vertex
of exactly one path $P(v,w)$. (ii) holds since $H$ is a simple graph. For
(iii), choose infinitely many pairwise disjoint pairs $\{v_n,w_n\}$ of
vertices of $G$, none of them containing $x$ if $x$ is original, and none
containing an endpoint of the path $P(v,w)$ on which $x$ lies if $x$ is
internal. The edges $e(v_n,w_n)$ are not incident with $x$, and no two of
them have a common endpoint. For (iv), no two original vertices are adjacent
in $H$, so a path from $v$ to $w$ through a third original vertex has length
at least $4$. A path from $v$ without a third original vertex begins with
some edge $e(v,u)$; since internal vertices have degree $2$, it then follows
$P(v,u)$ until it reaches $u$. So it ends at $w$ only if $u=w$, and then it
is $P(v,w)$.
\end{proof}

A \emph{path} in a structure $(X^*,Y^*,I^*)$ with $I^*\subseteq X^*\times Y^*$
is a sequence $x_0,y_1,x_1,\dots,y_k,x_k$ of distinct elements with
$x_l\in X^*$, $y_l\in Y^*$ and $(x_{l-1},y_l),(x_l,y_l)\in I^*$; its length
is $k$. For $(X,Y,I)$ these are the paths of $H$.

\begin{lemma}\label{lem:path}
Let $(X^*,Y^*,I^*)$ be isomorphic to $(X,Y,I)$, with $X^*$ and $Y^*$ disjoint
subsets of $\omega$.
From enumerations of $X^*$, $Y^*$ and $I^*$ one can compute, uniformly:
\begin{enumerate}
\item a list $\nu(0),\nu(1),\dots$ without repetitions of the elements of
$X^*$ that are incident with at least three elements of $Y^*$;
\item the graph $G^*$ with $V(G^*)=\omega$ in which distinct $i$ and $j$ are
adjacent if $\nu(i)$ and $\nu(j)$ are joined by a path of length $2$;
\item for distinct $i$ and $j$, the elements, in order, of the path
$P^*(i,j)$ of length at most $3$ from $\nu(i)$ to $\nu(j)$.
\end{enumerate}
For every isomorphism $\phi\colon(X,Y,I)\to(X^*,Y^*,I^*)$, the map
$g\colon i\mapsto\phi^{-1}(\nu(i))$ is an isomorphism from $G^*$ onto $G$, and
$\phi$ maps $P(g(i),g(j))$ onto $P^*(i,j)$ for all $i\ne j$. Every element of
$X^*\cup Y^*$ is some $\nu(i)$ or lies on some $P^*(i,j)$.
\end{lemma}
\begin{proof}
By Lemma~\ref{lem:H}(i), $\phi$ maps the original vertices onto the elements
of $X^*$ incident with at least three elements of $Y^*$. We list an element
of $X^*$ as soon as three distinct elements of $Y^*$ incident with it have
been enumerated; this gives (i), and $g$ is a bijection from $\omega$ onto
$V(G)$. For $i\ne j$, by Lemma~\ref{lem:H}(iv), the image under $\phi$ of
$P(g(i),g(j))$ is the only path of length at most $3$ from $\nu(i)$ to
$\nu(j)$, and its length is $2$ if $G(g(i),g(j))$ and $3$ otherwise. So a
simultaneous search for paths of length $2$ and of length $3$ from $\nu(i)$ to
$\nu(j)$ finds exactly one path, $P^*(i,j)$. This gives (ii) and (iii) and
shows that $g$ is an isomorphism. The last statement holds since every element
of $X\cup Y$ is original or lies on a path $P(v,w)$.
\end{proof}

For a set $Z$ let $\Fin(Z)$ be the set of finite subsets of $Z$. Let
\[
 L(G)=\{(A,B)\in\Fin(X)\times\Fin(Y): A\times B\subseteq I\},
\]
ordered by $(A,B)\le(A',B')$ if $A\subseteq A'$ and $B\supseteq B'$. If
$(A,B)$ and $(A',B')$ are in $L(G)$, then so are $(A\cup A',B\cap B')$ and
$(A\cap A',B\cup B')$: an edge in $B\cap B'$ is incident with every vertex in
$A\cup A'$, and a vertex in $A\cap A'$ with every edge in $B\cup B'$. So
$L(G)$ is a sublattice of the product of $\Fin(X)$, ordered by inclusion, and
$\Fin(Y)$, ordered by reverse inclusion, with
\[
 (A,B)\vee(A',B')=(A\cup A',B\cap B'),\qquad
 (A,B)\wedge(A',B')=(A\cap A',B\cup B').
\]
In particular $L(G)$ is distributive. Every interval is finite, since
\[
 [(A,B),(A',B')]\subseteq\{(A'',B''):A\subseteq A''\subseteq A',\
 B'\subseteq B''\subseteq B\}.
\]

When $V(G)=\omega$, we name the original vertex $v$ by $\langle0,v\rangle$,
$t(v,w)$ by $\langle1,v,w\rangle$, $e(v,w)$ by $\langle2,v,w\rangle$ and
$e'(v,w)$ by $\langle3,v,w\rangle$, using for $t(v,w)$ with $G(v,w)$, and for
$e'(v,w)$, the name with $v<w$, and we name
the elements of $L(G)$
by pairs of canonical indices of finite sets of names. The set of names of
elements of $L(G)$ and the lattice operations on it are computable from
$D(G)$, uniformly. Listing these names in increasing order gives a copy of
$L(G)$ that is computable uniformly in $D(G)$, the \emph{canonical
presentation} of $L(G)$, with which we identify $L(G)$. We use the elements
\[
 m=(\emp,\emp),\qquad p_x=(\{x\},\emp)\ (x\in X),\qquad
 q_y=(\emp,\{y\})\ (y\in Y).
\]
For a vertex $v$ of $G$, $p_v$ is the element named in Theorem~\ref{thm:main}.
In the canonical presentation, the maps $x\mapsto p_x$ and $y\mapsto q_y$
and their inverses are computable from $D(G)$.

An isomorphism $f\colon G\to G'$ maps $P(v,w)$ onto $P(f(v),f(w))$, so it
extends to an isomorphism $f_H$ of the corresponding graphs $H$ and $H'$ with
$f_H(t(v,w))=t(f(v),f(w))$, $f_H(e(v,w))=e(f(v),f(w))$ and
$f_H(e'(v,w))=e'(f(v),f(w))$. Then $L(f)(A,B)=(f_H[A],f_H[B])$ defines an
isomorphism $L(f)\colon L(G)\to L(G')$ with $L(f)(p_v)=p_{f(v)}$, and
$L(f'\circ f)=L(f')\circ L(f)$. On canonical presentations, $L(f)$ is
computable in $f\oplus D(G)\oplus D(G')$.

The intervals of $L(G)$ have the following form. Birkhoff's theorem
(Section~\ref{sec:pure}) represents a finite distributive lattice as the
lattice of down-sets of its partial order of join-irreducible elements; for
the intervals of $L(G)$ this partial order can be described explicitly, and it
has no three-element chain.

\begin{proposition}\label{prop:intervals}
Every interval of $L(G)$ is isomorphic to the lattice of down-sets of a
finite partial order with no three-element chain.
\end{proposition}
\begin{proof}
Let $a=(A_0,B_0)\le b=(A_1,B_1)$ in $L(G)$, and let $P=A_1\setminus A_0$
and $Q=B_0\setminus B_1$, two disjoint finite sets. Order $P\cup Q$ by letting
$y<x$ if $y\in Q$, $x\in P$ and $(x,y)\notin I$. This is a partial order with
no three-element chain, since every strict inequality goes from an element of
$Q$ to an element of $P$. For $S\subseteq P\cup Q$ let
\[
 \iota(S)=\bigl(A_0\cup(S\cap P),\ B_0\setminus(S\cap Q)\bigr).
\]
Every pair $(A,B)$ with $A_0\subseteq A\subseteq A_1$ and $B_1\subseteq
B\subseteq B_0$ is $\iota(S)$ for exactly one $S$, namely
$S=(A\setminus A_0)\cup(B_0\setminus B)$, and $\iota(S)\le\iota(S')$ if and
only if $S\subseteq S'$. Such a pair $\iota(S)$ belongs to $L(G)$ if and only
if every $x\in S\cap P$ is incident with every $y\in Q\setminus S$: the other
pairs $(x,y)$ with $x\in A$ and $y\in B$ have $x\in A_0$ and $y\in B_0$, or
$x\in A_1$ and $y\in B_1$, and are in $I$ since $a,b\in L(G)$. This holds if
and only if $S$ is a down-set. So $\iota$ is an isomorphism from the lattice
of down-sets onto the interval $[a,b]$.
\end{proof}

The next lemma gives the nontriviality of $L(G)$ and of the lattices
$\Lh(G)$ and $\Lt(G)$ of Section~\ref{sec:heyting}, in each language we use
for them. Those lattices contain $L(G)$ and consist of pairs $(A,B)$ in which
$A$ is a finite or cofinite set of vertices of $H$, ordered as $L(G)$, and
their automorphisms, also as co-Heyting algebras, preserve this order.

\begin{lemma}\label{lem:nontrivial}
Let $\cD$ be a structure whose universe is a set of pairs $(A,B)$, with $A$ a
finite or cofinite subset of $X$ and $B\subseteq Y$, that contains $L(G)$,
and whose automorphisms preserve the order given by inclusion in the first
coordinate and reverse inclusion in the second. Then $\cD$ is nontrivial.
\end{lemma}
\begin{proof}
Let $F\subseteq\cD$ be finite. Choose $x\in X$ that lies in no finite first
coordinate of an element of $F$, and any $x'\in X\setminus\{x\}$. Then $(\{x\},\emp)$ and
$(\{x,x'\},\emp)$ are not in $F$. Their transposition fixes $F$ pointwise,
but it is not an automorphism, since it reverses the strict inequality
$(\{x\},\emp)<(\{x,x'\},\emp)$.
\end{proof}

Nies interpreted finite bipartite graphs, with parameters, in finite
distributive lattices built from two Boolean algebras, one above the other,
with additional elements between them \cite[proof of Theorem~4.8]{Nies}. In
$L(G)$, the elements above $m$ are the $(A,\emp)$, which form a copy of
$\Fin(X)$; the elements below $m$ are the $(\emp,B)$, which form a copy of
$\Fin(Y)$ ordered by reverse inclusion; and the elements with both
coordinates nonempty are incomparable with $m$ and record the incidence
relation of $H$. We first recognize $m$ by the intervals that end or begin
at it (Lemma~\ref{lem:point}). Then Lemma~\ref{lem:H}(ii), which says that
two distinct vertices of $H$ have at most one common edge, lets us recognize the
elements $p_x$ and $q_y$ (Lemma~\ref{lem:sing}).

\begin{lemma}\label{lem:point}
The element $m$ is the only $u\in L(G)$ such that the intervals $[a,u]$ and
$[u,b]$ are Boolean algebras for all $a\le u\le b$. Hence every isomorphism
$L(G)\to L(G')$ maps $m$ to $m$.
\end{lemma}
\begin{proof}
The elements below $m$ are the $(\emp,B)$ and those above $m$ are the
$(A,\emp)$. For $a=(\emp,B)$ and $b=(A,\emp)$, the interval $[a,m]$ consists
of the $(\emp,B')$ with $B'\subseteq B$ and is isomorphic to the power set of
$B$ ordered by reverse inclusion, and $[m,b]$ is isomorphic to the power set
of $A$. Both are Boolean algebras.

Now let $u=(A,B)\ne m$. Suppose first that $A\ne\emp$. Choose $x\in A$ and,
by Lemma~\ref{lem:H}(iii), $y\in Y$ with $(x,y)\notin I$; then $y\notin B$.
In the interval $[(\emp,B\cup\{y\}),u]$ the element $(\emp,B)$ has no
complement. Indeed, a complement $(A',B')$ would satisfy
$(A',B'\cap B)=(A,B)$ and $(\emp,B'\cup B)=(\emp,B\cup\{y\})$, so
$(A',B')=(A,B\cup\{y\})$, which is not in $L(G)$ since $x\in A$ and
$(x,y)\notin I$. Suppose next that $B\ne\emp$. Choose $y'\in B$ and, since $y'$ has only two endpoints, $x'\in X$
with $(x',y')\notin I$; then $x'\notin A$. In the interval
$[u,(A\cup\{x'\},\emp)]$ the element $(A,\emp)$ has no complement. Indeed, a
complement $(A',B')$ would satisfy $(A'\cup A,\emp)=(A\cup\{x'\},\emp)$ and
$(A'\cap A,B')=(A,B)$, so $(A',B')=(A\cup\{x'\},B)$, which is not in $L(G)$
since $y'\in B$ and $(x',y')\notin I$. The last statement holds since
isomorphisms preserve intervals.
\end{proof}

The property in Lemma~\ref{lem:point} is expressed by a first-order formula.
By Remark~\ref{rem:noexist}, $m$ is not definable in $L(G)$ by an existential
formula without parameters.

For $p\ge m$ and $q\le m$ let
\begin{equation}\label{eq:R}
 R_m(p,q)\quad:\Longleftrightarrow\quad
 \exists z\,\bigl(z\vee m=p\ \&\ z\wedge m=q\bigr).
\end{equation}
For $z=(A,B)$ we have $z\vee m=(A,\emp)$ and $z\wedge m=(\emp,B)$. Hence,
for $p=(A,\emp)$ and $q=(\emp,B)$, the only possible witness is
$z=(A,B)$, and $R_m(p,q)$ holds if and only if $A\times B\subseteq I$. In
particular, every $z\in L(G)$ is determined by $z\vee m$ and $z\wedge m$, and
$R_m(p_x,q_y)$ holds if and only if $(x,y)\in I$.

\begin{lemma}\label{lem:sing}
In $(L(G),m)$ the sets $\{p_x:x\in X\}$ and $\{q_y:y\in Y\}$ are defined by
the existential formulas
\begin{align*}
 \sigma_X(p)&:\quad m<p\ \&\ \exists q_0,q_1<m\,
 \bigl(q_0\vee q_1=m\ \&\ R_m(p,q_0)\ \&\ R_m(p,q_1)\bigr),\\
 \sigma_Y(q)&:\quad q<m\ \&\ \exists p_0,p_1>m\,
 \bigl(p_0\wedge p_1=m\ \&\ R_m(p_0,q)\ \&\ R_m(p_1,q)\bigr).
\end{align*}
\end{lemma}
\begin{proof}
Let $p=(A,\emp)>m$, so $A\ne\emp$. If $q_0=(\emp,B_0)$ and $q_1=(\emp,B_1)$
witness $\sigma_X(p)$, then $B_0$ and $B_1$ are nonempty and disjoint, and
$A\times B_i\subseteq I$. Edges $y_0\in B_0$ and $y_1\in B_1$ are distinct and
both incident with every vertex in $A$, so $|A|=1$ by
Lemma~\ref{lem:H}(ii). Conversely, $p_x$ satisfies $\sigma_X$, witnessed by
$q_{y_0}$ and $q_{y_1}$ for two distinct edges $y_0,y_1$ at $x$, which exist
by Lemma~\ref{lem:H}(i). Dually, if $p_0=(A_0,\emp)$ and $p_1=(A_1,\emp)$
witness $\sigma_Y(q)$ for $q=(\emp,B)$, then $A_0$ and $A_1$ are nonempty and
disjoint, and $A_i\times B\subseteq I$; a vertex from each $A_i$ gives two
distinct vertices incident with every edge in $B$, so $|B|=1$. And $q_y$
satisfies $\sigma_Y$, witnessed by $p_{x_0}$ and $p_{x_1}$ for the two
endpoints $x_0,x_1$ of $y$.
\end{proof}
\section{Recovering the graph from a copy of its lattice}\label{sec:recover}

Let $\M$ be a copy of $L(G)$. By Lemma~\ref{lem:point}, all isomorphisms
from $L(G)$ onto $\M$ map $m$ to the same element, which we denote by
$m^{\M}$.

\begin{proposition}\label{prop:recover}
Let $\M$ be a copy of $L(G)$. Uniformly in $D(\M)$ and $m^{\M}$, one can
compute a graph $G_{\M}$ with $V(G_\M)=\omega$ and an isomorphism $\eta_{\M}$
from the canonical presentation of $L(G_{\M})$ onto $\M$. For every
isomorphism $\phi\colon L(G)\to\M$ there is an isomorphism
$g\colon G_{\M}\to G$ with $\eta_{\M}=\phi\circ L(g)$. In particular, the set
$V_{\M}=\{\eta_{\M}(p_i):i\in\omega\}$ is the image of
$\{p_v:v\in V(G)\}$ under every isomorphism $L(G)\to\M$. The set $V_{\M}$,
the bijection $\nu_{\M}\colon\omega\to V_{\M}$, $i\mapsto\eta_{\M}(p_i)$, and
its inverse are computable from $D(\M)$ and $m^{\M}$.
\end{proposition}
\begin{proof}
Write $m^*=m^{\M}$. Let $X^*$ and $Y^*$ be the sets of elements of $\M$ that
satisfy $\sigma_X$ and $\sigma_Y$ in $(\M,m^*)$, and let $I^*$ be the set of
pairs $(p,q)\in X^*\times Y^*$ with $R_{m^*}(p,q)$. These three sets are c.e.\
in $D(\M)$, uniformly in $m^*$. Fix an isomorphism $\phi\colon L(G)\to\M$.
Then $\phi(m)=m^*$, and by Lemma~\ref{lem:sing} and \eqref{eq:R} the map
$\phi'$ given by $x\mapsto\phi(p_x)$ and $y\mapsto\phi(q_y)$ is an
isomorphism from $(X,Y,I)$ onto $(X^*,Y^*,I^*)$.

Apply Lemma~\ref{lem:path} to $(X^*,Y^*,I^*)$; let $G_{\M}=G^*$, and let
$g\colon G_{\M}\to G$ be the isomorphism given there for $\phi'$. For a vertex
$x$ of the graph $H_{\M}$ built from $G_{\M}$, let $\chi(x)\in X^*$ be
$\nu(i)$ if $x$ is the original vertex $i$, and the element in the same
position on $P^*(i,j)$ if $x$ is an inner vertex of the path from $i$ to $j$
in $H_{\M}$; define $\chi(y)\in Y^*$ for edges $y$ of $H_{\M}$ in the same
way. Lemma~\ref{lem:path} makes $\chi$ computable from $D(\M)$ and $m^*$. For
$(A,B)\in L(G_{\M})$ let
\[
 p=\bigvee_{x\in A}\chi(x),\qquad q=\bigwedge_{y\in B}\chi(y),
\]
where an empty join or meet is $m^*$, search for $z\in\M$ with $z\vee m^*=p$
and $z\wedge m^*=q$, and let $\eta_{\M}(A,B)=z$.

We show that the search succeeds and that $\eta_{\M}=\phi\circ L(g)$. Since
$\phi'$ maps $P(g(i),g(j))$ onto $P^*(i,j)$, and $g_H$ maps every vertex or
edge of $H_{\M}$ to the one in the same position on the corresponding path
of $H$, we have $\phi(L(g)(p_x))=\phi(p_{g_H(x)})=\chi(x)$ and
$\phi(L(g)(q_y))=\chi(y)$ for all vertices $x$ and edges $y$ of $H_{\M}$. Since $(A,B)\vee m$ is the join of
the $p_x$ with $x\in A$ and $(A,B)\wedge m$ is the meet of the $q_y$ with
$y\in B$, the element $z=\phi(L(g)(A,B))$ satisfies $z\vee m^*=p$ and
$z\wedge m^*=q$, and by \eqref{eq:R}, transferred to $\M$ by the isomorphism
$\phi\circ L(g)$, it is the only such element. So
$\eta_{\M}=\phi\circ L(g)$ is an isomorphism, and
$V_{\M}=\phi[\{p_v:v\in V(G)\}]$.

To decide whether $p\in V_{\M}$, first check whether $m^*<p$; if not,
$p\notin V_{\M}$. If $m^*<p$, then $\phi^{-1}(p)=(A,\emp)$ with $A\ne\emp$,
and we search simultaneously for a witness to $\sigma_X(p)$ and for some $u$
with $m^*<u<p$. Exactly one of the two exists: if $|A|=1$ there is no such
$u$, and if $|A|\ge2$ there is one and $\sigma_X(p)$ fails by
Lemma~\ref{lem:sing}. In the second case $p\notin V_{\M}$. In the first case
$p\in X^*$, and we search simultaneously for three distinct elements of $Y^*$
incident with $p$ and for some $P^*(i,j)$ having $p$ as an inner vertex;
exactly one of the two exists by Lemmas~\ref{lem:H}(i) and \ref{lem:path}, and
$p\in V_{\M}$ in the first case only. Finally $\nu_{\M}(i)=\chi(i)=\nu(i)$,
and $\nu_{\M}^{-1}(p)$ for $p\in V_{\M}$ is found by listing $\nu$ until $p$
appears.
\end{proof}

\subsection{Functors between graphs and lattices}\label{sec:transfer}

For Theorem~\ref{thm:main}, parts (i) and (ii) of Theorem~\ref{thm:ebi},
Theorem~\ref{thm:heyting} and their corollaries the transfer from graphs to lattices uses the lattices
only through two properties, (A) and (B) below, and their nontriviality. The lattices $\Lh(G)$ and $\Lt(G)$ have them as well
(Section~\ref{sec:heyting}), and the following proposition derives the
conclusions from them once.

Suppose that to every countably infinite graph $G$ with $V(G)=\omega$ a
structure $\cL(G)$ with universe $\omega$ and elements $p_v\in\cL(G)$, for
$v\in V(G)$, are assigned, and to every isomorphism $f\colon G\to G'$ an
isomorphism $\cL(f)\colon\cL(G)\to\cL(G')$. Consider the following
properties.
\begin{enumerate}[label=(\Alph*)]
\item $D(\cL(G))$ is computable uniformly in $D(G)$, and $\cL(f)$ uniformly in
$f\oplus D(G)\oplus D(G')$. We have $\cL(\mathrm{id}_G)=\mathrm{id}$,
$\cL(f'\circ f)=\cL(f')\circ\cL(f)$ and $\cL(f)(p_v)=p_{f(v)}$. The set
$\{p_v:v\in V(G)\}$, the map $v\mapsto p_v$ and its inverse are computable
uniformly in $D(G)$.
\item For every copy $\M$ of $\cL(G)$ there is a finite tuple $\bar c^{\M}$
of elements of $\M$, depending only on $\M$, such that, by Turing functionals
that do not depend on $G$ or $\M$, one can compute from $D(\M)$ and
$\bar c^{\M}$ a graph $G_{\M}$ with $V(G_{\M})=\omega$,
an isomorphism $\eta_{\M}\colon\cL(G_{\M})\to\M$, and the set
$V_{\M}=\{\eta_{\M}(p_i):i\in\omega\}$; for every isomorphism
$\phi\colon\cL(G)\to\M$ there is an isomorphism $g\colon G_{\M}\to G$ with
$\eta_{\M}=\phi\circ\cL(g)$; and for $\M=\cL(G)$ itself, $\bar c^{\M}$ is
computable uniformly in $D(G)$.
\end{enumerate}
By Section~\ref{sec:lattice}, $L(G)$, with its canonical presentation and the
maps $L(f)$, has property (A), and by Proposition~\ref{prop:recover} it has
property (B), with $\bar c^{\M}=m^{\M}$; in the canonical presentation, $m$
is the element named by the pair of indices of the empty set. The structure
$(L(G),m)$, that is, $L(G)$ with $m$ named by a constant, has (A) and (B)
with $\bar c^{\M}$ empty, since then $m^{\M}$ is read off from $D(\M)$.

\begin{proposition}\label{prop:transfer}
Let $\cL$ have properties \textup{(A)} and \textup{(B)}, and suppose that
$\cL(G)$ is nontrivial for every countably infinite graph $G$ with
$V(G)=\omega$. In the statements below, graphs have vertex set $\omega$.
\begin{enumerate}
\item Statements \textup{(i)--(v)} of Theorem~\ref{thm:main} hold with $\cL$
in place of $L$. Every isomorphism $\psi\colon\cL(G)\to\cL(G')$
equals $\cL(f)$ for an isomorphism $f$ computable in
$\psi\oplus D(G)\oplus D(G')$, and a set computes a copy of $G$ if and only
if it computes a copy of $\cL(G)$.
\item Every class of structures that contains a copy of $\cL(G)$ for every
countably infinite graph $G$ is HKSS-complete.
\item If $\bar c^{\M}$ is empty for every copy $\M$ of every $\cL(G)$, then
for every countably infinite graph $G$ the structures $G$ and $\cL(G)$ are
effectively bi-interpretable, by formulas that do not depend on $G$.
\end{enumerate}
\end{proposition}
\begin{proof}
For a copy $\M$ of $\cL(G)$ let $\nu_{\M}(i)=\eta_{\M}(p_i)$. By (A) and (B),
$\nu_{\M}$ is a bijection from $\omega$ onto $V_{\M}$, computable from
$D(\M)$ and $\bar c^{\M}$, and so is its inverse, since $V_{\M}$ is
computable from them. If $\phi\colon\cL(G)\to\M$ is an isomorphism and $g$
is as in (B), then
\begin{equation}\label{eq:nu}
 \nu_{\M}(i)=\phi(\cL(g)(p_i))=\phi(p_{g(i)})\qquad(i\in\omega),
\end{equation}
so $V_{\M}=\phi[\{p_v:v\in V(G)\}]$ for every such $\phi$. Hence every
isomorphism $h\colon\M\to\N$ between copies maps $V_{\M}$ onto $V_{\N}$.

We define functors $F$ from the copies of countably infinite graphs to the
copies of the structures $\cL(G)$, and $E$ in the other direction, with
morphisms the isomorphisms. Let $F(G)=\cL(G)$ and $F(f)=\cL(f)$, and let
$E(\M)=G_{\M}$ and, for an isomorphism $h\colon\M\to\N$,
$E(h)=\nu_{\N}^{-1}\circ h\circ\nu_{\M}$. By (A), $F$ is a functor. To see
that $E(h)$ is an isomorphism from $G_{\M}$ onto $G_{\N}$, take an
isomorphism $\phi\colon\cL(G)\to\M$, and let $g$ and $g'$ be given by (B) for
$\phi$ and for $h\circ\phi\colon\cL(G)\to\N$. By \eqref{eq:nu},
$\nu_{\M}(i)=\phi(p_{g(i)})$ and $\nu_{\N}(j)=h(\phi(p_{g'(j)}))$, so
$E(h)=g'^{-1}\circ g$. Since every isomorphism maps $V_{\M}$ onto $V_{\N}$,
$E$ preserves identities and composition. For a graph $G$, let
$\rho_G\colon E(F(G))\to G$ map $i$ to the vertex $v$ with
$\nu_{\cL(G)}(i)=p_v$. By (B) for $\M=\cL(G)$ and $\phi=\mathrm{id}$, we
have $\eta_{\cL(G)}=\cL(g)$ for an isomorphism $g\colon G_{\cL(G)}\to G$, and
by \eqref{eq:nu}, $\rho_G=g$. Hence $\rho_G$ is an isomorphism and
\begin{equation}\label{eq:coh1}
 F(\rho_G)=\eta_{F(G)}.
\end{equation}
The maps $\eta_{\M}\colon F(E(\M))\to\M$ and $\rho_G$ are natural. For an
isomorphism $h\colon\M\to\N$, with $\phi$, $g$ and $g'$ as above,
$\eta_{\N}\circ F(E(h))=h\circ\phi\circ\cL(g')\circ\cL(g'^{-1}\circ g)
=h\circ\eta_{\M}$. For an isomorphism $f\colon G\to G'$ and $i\in\omega$, let
$v=\rho_G(i)$; then $F(f)(\nu_{\cL(G)}(i))=\cL(f)(p_v)=p_{f(v)}$, so
$E(F(f))(i)=\nu_{\cL(G')}^{-1}(p_{f(v)})$ and
$\rho_{G'}(E(F(f))(i))=f(\rho_G(i))$. Finally, for a copy $\M$ and
$i\in\omega$, let $a=\rho_{G_{\M}}(i)$, so that $\nu_{\cL(G_{\M})}(i)=p_a$;
then $E(\eta_{\M})(i)=\nu_{\M}^{-1}(\eta_{\M}(p_a))=\nu_{\M}^{-1}(\nu_{\M}(a))=a$,
that is,
\begin{equation}\label{eq:coh2}
 E(\eta_{\M})=\rho_{E(\M)}.
\end{equation}
By (A) and (B), $F(G)$ and $\rho_G$ are computable from $D(G)$, using for
$\rho_G$ the last clause of (B), and $F(f)$ from $D(G)\oplus f\oplus D(G')$;
$E(\M)$ and $\eta_{\M}$ are computable from $D(\M)$ and $\bar c^{\M}$, and
$E(h)$ from $D(\M)\oplus\bar c^{\M}\oplus h\oplus D(\N)\oplus\bar c^{\N}$, all by Turing
functionals that do not depend on the structures; the inverses of $\rho_G$
and $\eta_{\M}$, which are bijections of $\omega$, are computable from the
same data.

(i) We prove statements (i)--(v) of Theorem~\ref{thm:main} for $\cL$ in
turn. The first part of statement (i) is (A). Let
$\psi\colon\cL(G)\to\cL(G')$ be an isomorphism. Applying (B) to
$\M=\cL(G')$, a copy of $\cL(G)$ and of $\cL(G')$, with $\phi=\psi$ and with
$\phi=\mathrm{id}$, gives isomorphisms $g\colon G_{\M}\to G$ and
$g'\colon G_{\M}\to G'$ with $\psi\circ\cL(g)=\eta_{\M}=\cL(g')$. So
$\psi=\cL(g'\circ g^{-1})$ by (A). If $\cL(f)=\cL(f')$, then
$p_{f(v)}=p_{f'(v)}$ for all $v$, so $f=f'$; and $f(v)$ is the $w$ with
$\psi(p_v)=p_w$, which is computable in $\psi\oplus D(G)\oplus D(G')$ by
(A).

A set that computes a copy $G'$ of $G$ computes $F(G')$, a copy of
$\cL(G)$, and a set that computes a copy $\M$ of $\cL(G)$ computes
$E(\M)=G_{\M}$, a copy of $G$, since $\bar c^{\M}$ is a finite tuple. If $G$
is nontrivial, Knight's theorem (Section~\ref{sec:copies}) applies to $G$ and
$\cL(G)$, and both degree spectra equal the set of degrees of these sets.
This gives statement (ii).

Now let $G$ be computable. For statement (iii), fix a tuple $\bar v$ of
vertices, and
apply Lemma~\ref{lem:ebi} to $(G,\bar v)$ and $(\cL(G),p_{\bar v})$, with
$F(G',\bar v')=(F(G'),p_{\bar v'})$ and
$E(\M,\bar a)=(E(\M),\nu_{\M}^{-1}(\bar a))$, with the same maps on
isomorphisms, and with $\lambda_{(G',\bar v')}=\rho_{G'}^{-1}$ and
$\lambda'_{(\M,\bar a)}=\eta_{\M}^{-1}$. These maps preserve the named
tuples: if $\bar a=\phi(p_{\bar v})$ for an isomorphism
$\phi\colon\cL(G)\to\M$, then $\bar a\in V_{\M}$ and, with $g$ as in (B),
$\nu_{\M}^{-1}(\bar a)=g^{-1}(\bar v)$ by \eqref{eq:nu}, so
$E(\M,\bar a)$ is a copy of $(G,\bar v)$ and
$\eta_{\M}(p_{\nu_{\M}^{-1}(\bar a)})=\bar a$; and
$\rho_{G'}^{-1}(\bar v')=\nu_{\cL(G')}^{-1}(p_{\bar v'})$. Since
$\bar c^{\M}$ is a finite tuple, the computability conditions of
Lemma~\ref{lem:ebi} hold. So
$\dim_{\dd}(G,\bar v)=\dim_{\dd}(\cL(G),p_{\bar v})$ for every $\dd$, and
statement (iv) follows from Lemma~\ref{lem:ebi}(iii) applied to $G$ and
$\cL(G)$ in the same way.

For statement (v), let $f\colon\cL(G)\to\M$ be an isomorphism onto a
computable structure,
and let $g\colon G_{\M}\to G$ be as in (B) for $\phi=f$. By \eqref{eq:nu},
$f(p_{\bar v})=\nu_{\M}(g^{-1}(\bar v))$ for every tuple $\bar v$, so, writing
$h[S]$ for the coordinatewise image of $S$ under a map $h$,
\[
 f[U_S]=\nu_{\M}\bigl[g^{-1}[S]\bigr].
\]
Since $\nu_{\M}$ is a computable bijection from $\omega$ onto the computable
set $V_{\M}$, with computable inverse, $f[U_S]$ and $g^{-1}[S]$ are Turing
equivalent: a tuple is in $f[U_S]$ if it is in $V_{\M}^r$ and its image under
$\nu_{\M}^{-1}$ is in $g^{-1}[S]$, and a tuple is in $g^{-1}[S]$ if its image
under $\nu_{\M}$ is in $f[U_S]$. For the first reduction it matters that
$V_{\M}$ is computable and not only c.e. Also $f[U_S]=\nu_{\M}[g^{-1}[S]]$ is
c.e.\ if $g^{-1}[S]$ is. Since $G_{\M}$
is a computable copy of $G$, via $g$, this shows that
$\DgSp_{\cL(G)}(U_S)\subseteq\DgSp_G(S)$, and that $U_S$ is intrinsically
c.e.\ if $S$ is. Conversely, if $h\colon G\to G'$ is an isomorphism onto a
computable graph, then $\cL(h)$ is an isomorphism onto the computable
structure $\cL(G')$, and $\cL(h)[U_S]=\{p_{\bar w}:\bar w\in h[S]\}$ is
Turing equivalent to $h[S]$ by (A). So
$\DgSp_G(S)\subseteq\DgSp_{\cL(G)}(U_S)$.

(ii) Let $G_0$ be a nontrivial countable directed graph. By
\cite[Theorem~1.22]{HKSS} there is a nontrivial simple graph $G$, which we take with vertex set $\omega$, that
satisfies clauses (1) and (2) of Section~\ref{sec:copies} with $G_0$ in place
of $G$ and $G$ in place of $\cA$. A finite structure is trivial, so $G$ is
countably infinite. We show that $\cL(G)$, which is nontrivial, satisfies
(1) and (2) with $G_0$ in place of $G$ and $\cL(G)$ in place of $\cA$; we use
statements (ii), (iii) and (v) of Theorem~\ref{thm:main} for $\cL$. For
(1), $\DgSp(\cL(G))=\DgSp(G)=\DgSp(G_0)$. For (2), suppose that $G_0$
is computably presentable. Then so is $G$, by (1) for $G$, and we identify
$G$ with a computable copy. Clause (2a) follows from statement (iii) with
the empty tuple. For (2b), given
$x\in G_0$, take a vertex $a$ of $G$ with
$\dim_{\mathbf 0}(G,a)=\dim_{\mathbf 0}(G_0,x)$; then
$\dim_{\mathbf 0}(\cL(G),p_a)=\dim_{\mathbf 0}(G,a)$. For (2c), given
$S\subseteq G_0$, take $S'\subseteq V(G)$ with $\DgSp_G(S')=\DgSp_{G_0}(S)$
that is intrinsically c.e.\ if $S$ is; by statement (v) with $r=1$, the set
$U_{S'}$ has $\DgSp_{\cL(G)}(U_{S'})=\DgSp_G(S')$, and it is intrinsically c.e.\ if
$S'$ is.

(iii) Let $\cC$ be the class of countably infinite graphs with universe
$\omega$, $\cD$ the class of all structures with universe $\omega$ in the
language of the structures $\cL(G)$, and $\cD'$ the class of the copies of
the structures $\cL(G)$ for $G\in\cC$. With $\bar c^{\M}$ empty, the
functors $F$ and $E$ and the maps $\Lambda^{D(G)}=\rho_G^{-1}$ and
$\Lambda'^{D(\M)}=\eta_{\M}^{-1}$ are given by Turing functionals that do
not depend on the structures. They are natural, since $\rho$ and $\eta$ are,
and they satisfy \eqref{eq:coherence}, since $F$ and $E$ preserve inverses
and \eqref{eq:coh1} and \eqref{eq:coh2} hold. So, for each $G\in\cC$, the
graph $G$ and the structure $\cL(G)$ are computably bi-transformable, hence
effectively bi-interpretable by \cite[Theorem~9]{HTMM}, and by
\cite[Theorem~12]{HTMM} and its proof (Section~\ref{sec:interp}) there are
formulas that do not depend on $G$ which define in $G$ an effective
interpretation of a structure isomorphic to $F(G)=\cL(G)$ and an effective
bi-interpretation between the two.
\end{proof}

\begin{proof}[Proof of Theorem~\ref{thm:main}]
The canonical presentation of $L(G)$ is computable uniformly in $D(G)$, and
its intervals are finite (Section~\ref{sec:lattice}). By
Lemma~\ref{lem:nontrivial}, $L(G)$ is nontrivial, and it has properties (A)
and (B). So statements (i)--(v) hold by
Proposition~\ref{prop:transfer}(i), and the classes of distributive lattices
and of distributive lattices in which every interval is finite are
HKSS-complete by Proposition~\ref{prop:transfer}(ii). By
Proposition~\ref{prop:intervals}, so is the class of distributive lattices
in which every interval is isomorphic to the lattice of down-sets of a
finite partial order with no three-element chain.
\end{proof}

\subsection{The corollaries}\label{sec:corollaries}

We prove Corollaries~\ref{cor:turetsky}, \ref{cor:delta} and
\ref{cor:index} for a general $\cL$, so that the proofs also give
Corollary~\ref{cor:heyting} in Section~\ref{sec:heyting}. In this section
$\cL$ has properties (A) and (B), and every $\cL(G)$ is nontrivial. For an
infinite computable structure $\cA$, let $G$ be a computable copy of the
infinite graph $G_{\cA}$ of Theorem~\ref{thm:graphs}. By Lemma~\ref{lem:ebi} and
Proposition~\ref{prop:transfer}(i),
\begin{equation}\label{eq:chain}
 \dim_{\dd}(\cA)=\dim_{\dd}(G)=\dim_{\dd}(\cL(G))\ \text{ for every }\dd,
\end{equation}
and, for every computable ordinal $\alpha\ge1$, $\cA$, $G$ and $\cL(G)$
are relatively $\Delta^0_\alpha$-categorical or not together; the canonical
presentation of $\cL(G)$ is computable. For $\cL=L$, every interval of
$\cL(G)$ is finite.

\begin{proof}[Proof of Corollary~\ref{cor:turetsky}]
Let $\cT$ be Turetsky's computable, computably categorical structure of
noncomputable Scott rank \cite[Theorem~2]{Tur}. By \cite[Proposition~1]{Tur},
$\cT$ is not relatively $\Delta^0_\alpha$-categorical for any computable
ordinal $\alpha\ge1$; in particular $\cT$ is infinite, since a finite structure
is relatively $\Delta^0_1$-categorical. By \eqref{eq:chain} with $\cA=\cT$, the same holds for
$\cL(G)$, which is computably categorical, and by \cite[Proposition~1]{Tur}
its Scott rank is not computable. This proves (i).

For (ii), let $\cA$ be Turetsky's computable structure of computable
dimension $2$ with two computable copies between which there is no
hyperarithmetical isomorphism \cite[Corollary~3]{Tur}. It is infinite, since a
finite structure has computable dimension $1$. Then
$\dim_{\dd}(\cA)=2$ for every hyperarithmetical degree $\dd$, since every
computable copy of $\cA$ is computably isomorphic to one of the two, and
they are not $\dd$-computably isomorphic. By
\eqref{eq:chain}, $\dim_{\dd}(\cL(G))=2$ for every hyperarithmetical degree
$\dd$, $\dd=\mathbf 0$ included. Let $\M_1$ and $\M_2$ be computable copies of
$\cL(G)$ that are not computably isomorphic; every computable copy of $\cL(G)$
is computably isomorphic to $\M_1$ or to $\M_2$. A hyperarithmetical
isomorphism between $\M_1$ and $\M_2$ would be $\dd$-computable for a hyperarithmetical degree $\dd$,
and then every computable copy of $\cL(G)$ would be $\dd$-computably
isomorphic to $\M_1$, so $\dim_{\dd}(\cL(G))=1$; hence there is none.

For (iii), fix $n\ge1$ and a computable structure $\cC$ of computable
dimension $n$. For $n\ge2$ such structures were constructed by Goncharov
\cite{Gon} (see \cite[Section~12.6]{AK} and \cite[Theorem~1.4]{HKSS}); for
$n=1$ any computably categorical computable structure will do. Let $\cA$ be a
computable copy of the disjoint union of $\cC$ and $\cT$ as in
Section~\ref{sec:copies}, with functions replaced by their graphs and symbols
renamed so that the two languages are disjoint. By \eqref{eq:union}, $\cA$
has computable dimension $n\cdot1=n$, and it is not relatively
$\Delta^0_\alpha$-categorical for any computable $\alpha\ge1$, since $\cT$ is
not. By \eqref{eq:chain} the same holds for $\cL(G)$, so its Scott rank is
not computable by \cite[Proposition~1]{Tur}.
\end{proof}

\begin{proof}[Proof of Corollary~\ref{cor:delta}]
For $n=1$, let $G$ be the complete graph on $\omega$. Every bijection between
two copies of $G$ is an isomorphism, so $\dim_{\dd}(G)=1$ for every $\dd$, and
by Proposition~\ref{prop:transfer}(i) the same holds for $\cL(G)$. Let
$n\ge2$. By \cite[Theorem~6.3]{GHKMMS} there is a computable structure $\cA$ of
$\Delta^0_\alpha$-dimension $n$; it is infinite, since all isomorphisms
between finite structures are computable. Let $\dd$ be the degree of
Section~\ref{sec:copies} with $\dim_{\dd}(\cA)=n$. By \eqref{eq:chain},
$\dim_{\dd}(\cL(G))=n$, so $\cL(G)$ has $\Delta^0_\alpha$-dimension $n$.
\end{proof}

The proof of Corollary~\ref{cor:delta} transfers the dimension at a single
Turing degree, the degree $\dd$ of the set that defines $\Delta^0_\alpha$, by
\eqref{eq:chain}. It uses \cite[Theorem~6.3]{GHKMMS} with the convention for
$\Delta^0_\alpha$ of Section~\ref{sec:copies}, which is that of Ash and Knight
\cite[Sections~5.1 and 5.4]{AK} and is the setting of \cite{GHKMMS}. That
theorem concerns successor ordinals; for limit ordinals the corresponding
question is \cite[Problem~4]{GHKMMS}.

The proof of Corollary~\ref{cor:index} uses the following consequence of the
work of Downey, Kach, Lempp, Lewis-Pye, Montalb\'an and Turetsky, who proved
that the index set of computably categorical computable structures is
$\Pi^1_1$-complete \cite[Theorem~5.2]{DKLLMT}. Their structures have
languages $L_\alpha$ that vary with the input, and some of their relations
are only c.e.; they note that such a structure can be replaced by a
computable graph, using loops to label the nodes of their trees in place of
the unary relations \cite[paragraph following Definition~2.4]{DKLLMT}, and
their proof of \cite[Theorem~5.2]{DKLLMT}, which is about computable
structures, uses this implicitly, since the structures it constructs are of
this kind. We write the
conversion out, for two reasons. First, the computable relations of these
structures must remain computable in every computable copy of the graph, so
each of them is coded both where it holds and where it fails. For instance,
in the computably categorical structure $(\omega,R)$ with $R$ the set of even
numbers, mark the elements by loops and the elements of $R$ by attached
cycles. There is a computable copy of the resulting graph, with marked
vertices $c_0,c_1,\dots$, in which the cycle is attached to each $c_{2n}$ at
the outset and to $c_{2n+1}$ at the stage at which $n$ enters a c.e.\ set $K$
that is not computable; it is a copy because $K$ is coinfinite. In this copy
the marked vertices that carry a cycle form a set that computes $K$, while in
the copy in which the cycles are attached exactly to the $c_{2n}$ this set is
computable. A computable isomorphism between the two copies would carry the
one set onto the other, so the two copies are not computably isomorphic.
Second, the conversion has to be uniform in the language.

\begin{lemma}\label{lem:dkllmt-graphs}
For every $\Pi^1_1$ set $W$ there is a uniformly computable sequence
$(\cC_e)_{e\in\omega}$ of structures with one binary relation such that
$\cC_e$ is computably categorical if and only if $e\in W$.
\end{lemma}
\begin{proof}
In the proof of \cite[Theorem~5.2]{DKLLMT}, Downey, Kach, Lempp, Lewis-Pye,
Montalb\'an and Turetsky obtain from a computable sequence $(\alpha_e)_{e\in\omega}$, given by
a result of Feferman and Spector, structures $\cA_{\alpha_e}$, uniformly in
$e$, that are computably categorical in the sense of
\cite[Definition~2.4]{DKLLMT} if and only if $e\in W$. The language
$L_\alpha$ of $\cA_\alpha$ consists of a binary relation symbol $E$ and unary
relation symbols $R_\beta$, $M_m$ and $L_m$, and $\cA_\alpha$ is given by an
$L_\alpha$-computable presentation \cite[Definition~2.3]{DKLLMT}: its domain
is a c.e.\ set, on which $E$, the $R_\beta$ and the $M_m$ are uniformly
computable and the $L_m$ are uniformly c.e. Computable categoricity in the
sense of \cite[Definition~2.4]{DKLLMT} means that any two
$L_\alpha$-computable presentations are computably isomorphic.

Let $\kappa(S_\circ)=0$, where $S_\circ$ stands for the unary relation
$E(a,a)$, and let $\kappa(R_\beta)=3\beta+1$, $\kappa(M_m)=3m+2$ and
$\kappa(L_m)=3m+3$ for all $\beta,m\in\omega$; thus $\kappa$ is computable and
injective, and it does not depend on $\alpha$.
For an $L_\alpha$-computable presentation $\cB$ let $\Gamma(\cB)$ be the
directed graph whose vertices are the elements of $\cB$ and new vertices, and
whose edges are as follows. Each element of $\cB$ carries a loop, and no new
vertex does. For distinct elements $a$ and $b$ there is an edge from $a$ to
$b$ if and only if $E(a,b)$. For each element $a$ and each $S$ among
$S_\circ$, the $R_\beta$ and the $M_m$ of $L_\alpha$, there is a directed
cycle through $a$ whose other vertices are new, of length $2\kappa(S)+3$ if $S(a)$
holds and of length $2\kappa(S)+4$ otherwise; for each $L_m$ of $L_\alpha$ and each
$a\in L_m$ there is such a cycle of length $2\kappa(L_m)+3$. Different cycles have
no new vertex in common, and there are no other edges. Every new vertex has exactly one incoming and one
outgoing edge, so a directed cycle (which has no repeated vertex) through an
element $a$ whose other vertices carry no loop is one of the cycles through
$a$ just described; since $\kappa$ is injective, their lengths are at least
$3$ and pairwise different, so through each element $a$ there is, for each
length, at most one directed cycle of that length whose other vertices carry
no loop. The set of $\beta$ with $R_\beta$ in $L_\alpha$ is c.e., uniformly in
$\alpha$ \cite[Section~2.2 and Convention~3.7]{DKLLMT}. Enumerating the
elements of $\cB$ and the symbols of $L_\alpha$, adding each element with its
loop and its edges to the elements already present, and, dovetailing over
the elements and the symbols, adding the cycles, each new vertex with its
edges to the vertices already present, gives a computable copy of
$\Gamma(\cB)$, uniformly in $\alpha$ and in an index of $\cB$: every edge is
added together with the later of its two endpoints, and if $\cB$ is nonempty,
as the structures $\cA_\alpha$ are, then $\Gamma(\cB)$ is infinite, since every
element lies on a cycle for each $M_m$.

Conversely, from a computable copy $\cG$ of $\Gamma(\cB)$ one obtains,
uniformly, an $L_\alpha$-computable presentation $\cB_{\cG}$ isomorphic to
$\cB$: its domain is the computable set of vertices with a loop; $E(a,b)$ for
$a\neq b$ is the edge relation; for $S$ among $S_\circ$, the $R_\beta$ and the
$M_m$, $S(a)$ is decided by searching for a directed cycle through $a$ of
length $2\kappa(S)+3$ or $2\kappa(S)+4$ whose other vertices carry no loop,
exactly one of which exists; and $L_m$ is enumerated by searching for such
cycles of length $2\kappa(L_m)+3$. For the copy $\cG$ of $\Gamma(\cB)$ built
from $\cB$, the map sending each element of $\cB$ to its vertex is a
computable isomorphism from $\cB$ onto $\cB_{\cG}$, and its inverse is
computable. A computable isomorphism between computable copies $\cG$ and
$\cG'$ restricts to a computable isomorphism from $\cB_{\cG}$ onto
$\cB_{\cG'}$. Conversely, a computable isomorphism $f$ from $\cB_{\cG}$ onto
$\cB_{\cG'}$ extends to a computable isomorphism from $\cG$ onto $\cG'$: each
new vertex $v$ of $\cG$ lies on exactly one of the cycles, which is the only
directed cycle through $v$ and is found by search; it passes through exactly
one vertex $a$ with a loop, and $f(a)$ lies on exactly one cycle of the same
length whose other vertices carry no loop; the cycles are mapped onto each
other. Hence $\cA_\alpha$ is computably categorical in the sense of
\cite[Definition~2.4]{DKLLMT} if and only if $\Gamma(\cA_\alpha)$ is
computably categorical: for two $L_\alpha$-computable presentations $\cB$ and
$\cB'$ of $\cA_\alpha$, a computable isomorphism between the copies of
$\Gamma(\cB)$ and $\Gamma(\cB')$ built from them gives one from $\cB$ onto
$\cB'$ through $\cB_{\cG}$ and $\cB_{\cG'}$; and for two computable copies
$\cG$ and $\cG'$ of $\Gamma(\cA_\alpha)$, a computable isomorphism from
$\cB_{\cG}$ onto $\cB_{\cG'}$ extends to one from $\cG$ onto $\cG'$. Let
$\cC_e$ be the computable copy of $\Gamma(\cA_{\alpha_e})$ obtained in this
way. Then $(\cC_e)_{e\in\omega}$ is a uniformly computable sequence of
structures with one binary relation, and $\cC_e$ is computably categorical if
and only if $e\in W$.
\end{proof}

\begin{proof}[Proof of Corollary~\ref{cor:index}]
We show more generally: if $K$ is a class of structures, in a finite
language, axiomatized by finitely many first-order sentences, possibly
together with the condition that every interval is finite, and $\cL(G)\in K$
for every $G$, then for every $k\ge1$ the index set of the computable
members of $K$ of computable dimension at most $k$ is $\Pi^1_1$-complete.
For the classes of the corollary take $\cL=L$.

For the upper bound, the set of $e$ such that $\varphi_e$ is total and is the
characteristic function of the atomic diagram of a member $\M_e$ of $K$ with
universe $\omega$ or a finite initial segment of $\omega$ is arithmetical,
also with the condition that every interval of $\M_e$ is finite: for all
$a\le b$ there is a finite list containing every element of $[a,b]$. For
such $e$, the computable dimension of $\M_e$ is greater than $k$ if and only
if there are $e_1,\dots,e_{k+1}$ and functions $f_1,\dots,f_{k+1}$ such that
each $\varphi_{e_i}$ is the characteristic function of the atomic diagram of
a structure $\M_{e_i}$, each $f_i$ is an isomorphism from $\M_e$ onto
$\M_{e_i}$, and no two of the $\M_{e_i}$ are computably isomorphic. The last
condition is arithmetical in $e_1,\dots,e_{k+1}$, so the whole condition is
$\Sigma^1_1$, and the index set is $\Pi^1_1$.

For hardness, fix a $\Pi^1_1$ set $W$, and let $(\cC_e)_{e\in\omega}$ be the
uniformly computable sequence of Lemma~\ref{lem:dkllmt-graphs}.

Fix $n$ with $2^n>k$. Let $\mathcal U_e$ be a computable copy of the disjoint union,
as in Section~\ref{sec:copies}, of $n$ copies of $\cC_e$, with the binary
relation symbol renamed in each copy, and the infinite pure set. It can be
found uniformly in $e$: the universe of each part is decidable from its
atomic diagram, and the pure set is infinite, so listing the pairs $(i,x)$
with $x$ in the universe of the $i$-th part in increasing order of their codes
gives a copy with universe $\omega$. The language of $\mathcal U_e$ does not depend
on $e$, and $\mathcal U_e$ is infinite. The infinite pure set is computably
categorical, so by \eqref{eq:union}, $\mathcal U_e$ has computable dimension $1$ if
$e\in W$, and at least $2^n>k$ otherwise. By Theorem~\ref{thm:graphs} a
computable copy $G_e$ of $G_{\mathcal U_e}$ can be found uniformly in $e$, and by
(A) the structure $\cL(G_e)$ is computable uniformly in $D(G_e)$. By
\eqref{eq:chain}, $\cL(G_e)$ has the computable dimension of $\mathcal U_e$. So the
map taking $e$ to an index for the atomic diagram of $\cL(G_e)$ is a
many-one reduction of $W$ to the index set.
\end{proof}

\section{Bounded lattices, Heyting algebras and bi-Heyting
algebras}\label{sec:heyting}

In this section we define the lattices $\Lh(G)$ and $\Lt(G)$, show that they
have properties (A) and (B) of Section~\ref{sec:transfer} in each of the
languages of Theorem~\ref{thm:heyting}, and prove Theorem~\ref{thm:heyting}
and Corollaries~\ref{cor:heyting} and \ref{cor:spectra}. Throughout, $G$ is a
countably infinite graph, and $H$, $X$, $Y$ and $I$ are as in
Section~\ref{sec:lattice}.

We recall some facts about the algebras defined in
Section~\ref{sec:intro-heyting}. In a Heyting algebra, $a\to c$ is the
largest $z$ with $a\wedge z\le c$, and in a co-Heyting algebra,
$a\dotminus c$ is the least $z$ with $a\le c\vee z$. A Heyting algebra is
distributive: $a\wedge(b\vee c)\le z$ holds if and only if $b\vee c\le a\to
z$, that is, if and only if $a\wedge b\le z$ and $a\wedge c\le z$, so
$a\wedge(b\vee c)=(a\wedge b)\vee(a\wedge c)$. Dually, a co-Heyting algebra is
distributive. The bounds and the two operations are determined by the order.
Hence an isomorphism between the lattice reducts of two Heyting algebras,
two co-Heyting algebras or two bi-Heyting algebras preserves the bounds and
the operations, and the isomorphisms between two such algebras are exactly
the isomorphisms between their lattice reducts. If $\cD=(D,\wedge,\vee,\to,0,1)$
is a Heyting algebra, then its order dual
$\cD^\partial=(D,\vee,\wedge,\dotminus,1,0)$, with $a\dotminus c=c\to a$, is a
co-Heyting algebra: in the reversed order, the conditions $a\dotminus c\le z$
and $a\le c\vee z$ say that $z\le c\to a$ and that $c\wedge z\le a$, which are
equivalent.

\subsection{The lattices}\label{sec:hatlattices}
Let $\FC(Z)$ be the Boolean algebra of finite and cofinite subsets of a set
$Z$, and let
\[
 \Lh(G)=\{(A,B)\in\FC(X)\times\FC(Y): A\times B\subseteq I\},
\]
with the order and the operations given by the same formulas as for $L(G)$.
As in Section~\ref{sec:lattice}, $\Lh(G)$ is a sublattice of the product of
$\FC(X)$ and of $\FC(Y)$ ordered by reverse inclusion, so it is distributive,
with least element $0=(\emp,Y)$ and greatest element $1=(X,\emp)$. If $A$ and
$B$ are both nonempty, then $|A|\le2$, since an edge in $B$ has two endpoints,
and $B$ is finite, since a vertex in $A$ misses infinitely many edges
(Lemma~\ref{lem:H}(iii)). So the elements of $\Lh(G)$ that are not in $L(G)$
are the $(A,\emp)$ with $A$ cofinite and the $(\emp,B)$ with $B$ cofinite.
When $V(G)=\omega$, representing a cofinite set by its finite complement
gives a copy of $\Lh(G)$, its \emph{canonical presentation}, computable
uniformly in $D(G)$.

For $F\subseteq Y$ and $U\subseteq X$ let
\[
 X_F=\{x\in X:\{x\}\times F\subseteq I\},\qquad
 Y_U=\{y\in Y:U\times\{y\}\subseteq I\},
\]
and write $Y_x=Y_{\{x\}}$ for the set of edges at a vertex $x$ of $H$. Thus
$X_\emp=X$ and $Y_\emp=Y$. If $F\ne\emp$, then $X_F$ is contained in the set
of endpoints of an edge in $F$, so $|X_F|\le2$; if $F$ is cofinite, then
$X_F=\emp$ by Lemma~\ref{lem:H}(iii). If $|U|\ge2$, then $|Y_U|\le1$ by
Lemma~\ref{lem:H}(ii), and if $|U|\ge3$, then $Y_U=\emp$. For a vertex $v$
of $G$ we have $Y_v=\{e(v,w):w\ne v\}$, which is infinite and coinfinite by
Lemma~\ref{lem:H}(i) and (iii); for an internal vertex $x$, $|Y_x|=2$.

The pseudo-difference $p_v\dotminus m$ would have to be $(\{v\},Y_v)$, which
is not in $\Lh(G)$ (Lemma~\ref{lem:ops}). We therefore allow more sets of
edges in the second coordinate. Let $\cE$ be the Boolean algebra of subsets
of $Y$ generated by the finite sets and the sets $Y_v$ for the vertices $v$
of $G$, and let
\[
 \Lt(G)=\{(A,B)\in\FC(X)\times\cE:A\times B\subseteq I\},
\]
with the order and the operations given by the same formulas as for $L(G)$.
As before, $\Lt(G)$ is a distributive lattice with least element $0=(\emp,Y)$
and greatest element $1=(X,\emp)$. Since $\FC(Y)\subseteq\cE$, the lattice
$\Lh(G)$ is a sublattice of $\Lt(G)$ with the same bounds, and both contain
$L(G)$. In both lattices the interval $[m,1]$ consists of the $(A,\emp)$ with
$A\in\FC(X)$, and the interval $[0,m]$ of the $(\emp,B)$ with $B$ in
$\FC(Y)$, respectively in $\cE$; so both intervals are Boolean algebras,
isomorphic to $\FC(X)$ and to $\FC(Y)$, respectively $\cE$, ordered by
reverse inclusion.

\begin{lemma}\label{lem:normal}
Every $B\in\cE$ can be written as
$B=B_0\mathbin{\triangle}\bigcup_{v\in W}Y_v\mathbin{\triangle}J$, where
$\triangle$ denotes symmetric difference, $B_0\in\{\emp,Y\}$, $W$ is a finite
set of vertices of $G$ and $J$ is a finite set of edges; and $B_0$, $W$ and
$J$ are determined by $B$.
\end{lemma}
\begin{proof}
For a finite set $W$ of vertices of $G$ write
$S_W=\bigcup_{v\in W}Y_v$. No edge of $H$ joins two vertices of $G$, so the
sets $Y_v$ are pairwise disjoint, and $S_W\cap S_{W'}=S_{W\cap W'}$,
$S_W\setminus S_{W'}=S_{W\setminus W'}$ and
$S_W\mathbin{\triangle}S_{W'}=S_{W\triangle W'}$. Each $Y_v$ is infinite,
and $Y\setminus S_W$ contains $Y_w$ for every vertex $w\notin W$, so it is
infinite. Let $\mathcal F$ be the family of sets of the displayed form. It
contains the finite sets and the sets $Y_v$, and it is closed under
complements, which change $B_0$. The intersection of two members of
$\mathcal F$ differs by a finite set from $S_{W\cap W'}$, $S_{W\setminus W'}$,
$S_{W'\setminus W}$ or $Y\setminus S_{W\cup W'}$, according to the values of
$B_0$, and a set
that differs by a finite set from a member of $\mathcal F$ is in
$\mathcal F$. So $\mathcal F$ is a Boolean algebra contained in $\cE$ that
contains the generators of $\cE$, and $\mathcal F=\cE$. If
$B_0\mathbin{\triangle}S_W\mathbin{\triangle}J=
B'_0\mathbin{\triangle}S_{W'}\mathbin{\triangle}J'$, then
$B_0\mathbin{\triangle}B'_0\mathbin{\triangle}S_{W\triangle W'}=
J\mathbin{\triangle}J'$ is finite. If $B_0=B'_0$, it follows that
$W\triangle W'=\emp$, since each $Y_v$ is infinite, and then $J=J'$. If
$B_0\ne B'_0$, it follows that $Y\setminus S_{W\triangle W'}$ is finite,
which is false.
\end{proof}

When $V(G)=\omega$, we name an element $B$ of $\cE$ by $B_0$, the canonical
index of $W$, and the canonical index of the set of names of the edges in
$J$, and an element $(A,B)$ of $\Lt(G)$ by the pair of the names of $A$, as
for $\Lh(G)$, and of $B$. An edge $e(w,u)$ lies in $Y_v$ if and only if
$w=v$, and no edge $e'(w,u)$ lies in any $Y_v$. So it can be decided from
$D(G)$ whether a given edge lies in a named set, and the names of Boolean
combinations of named sets are computable from $D(G)$: their parts $B_0$ and
$W$ are computed from those of the arguments as in the proof of
Lemma~\ref{lem:normal}, and their finite parts from the membership of the
finitely many edges in the finite parts of the arguments. The condition
$A\times B\subseteq I$ holds if $A$ or $B$ is empty; otherwise it holds if
and only if $A$ is finite and $B\subseteq Y_x$ for every $x\in A$. Here $Y_x$
is a generator if $x$ is a vertex of $G$ and an explicit two-element set
otherwise, so the name of $B\setminus Y_x$ is computed as above, and
$B\subseteq Y_x$ holds if and only if this name is that of the empty set,
with $B_0=\emp$, $W=\emp$ and $J=\emp$. Listing the names of the elements of $\Lt(G)$ in
increasing order gives a copy of $\Lt(G)$, its \emph{canonical
presentation}, computable uniformly in $D(G)$. On the canonical
presentations of $\Lh(G)$ and $\Lt(G)$ the maps $x\mapsto p_x$ and
$y\mapsto q_y$ and their inverses are computable from $D(G)$, as for $L(G)$.

The proofs of \eqref{eq:R} and of Lemma~\ref{lem:sing} use only that the
elements are the pairs $(A,B)$ with $A\times B\subseteq I$, with the order and
the operations given coordinatewise, and Lemma~\ref{lem:H}(i) and (ii). So they hold
in $\Lh(G)$ and in $\Lt(G)$; in particular every element $z$ is determined
by $z\vee m$ and $z\wedge m$. In both lattices a cofinite set of vertices, or
of edges, is paired only with $\emp$, since an edge has two endpoints and a
vertex misses infinitely many edges.

\begin{lemma}\label{lem:bounds}
There is an existential formula $\theta(u)$ in the language
$\{\wedge,\vee,0,1\}$ that defines $m$ in $\Lh(G)$ and in $\Lt(G)$, for
every countably infinite graph $G$.
\end{lemma}
\begin{proof}
For $u$ in one of the two lattices let $R_u$ be \eqref{eq:R} with $u$ in
place of $m$. Let $\theta(u)$ say that there are $a_1,\dots,a_5>u$,
$b_1,b_2\le u$ and $c_1,c_2>0$ with
\[
 a_j\wedge a_k=u\ (j\ne k),\qquad a_1\vee\dots\vee a_5=1,\qquad
 b_1\vee b_2=u,
\]
and, for $i=1,2$,
\[
 c_i\wedge b_i=0,\qquad R_u(a_{2i-1},b_i),\qquad R_u(a_{2i},b_i).
\]
This is an existential formula. Five elements $a_j$ are needed for $m$ to
satisfy $\theta$: an $a_j$ with cofinite first coordinate cannot satisfy
$R_m(a_j,b_i)$ when $b_i<m$, since the witness would pair a cofinite set of
vertices with a nonempty set of edges. So $a_1,\dots,a_4$ carry the incidence
conditions, and $a_5$ completes the join.

The formula holds of $m$, in both lattices. Indeed, by Lemma~\ref{lem:H}(iii)
there are edges $y_1,y_2$ of $H$ without a common endpoint. Let $b_i=q_{y_i}$
and $c_i=(\emp,Y\setminus\{y_i\})$; let $a_{2i-1}$ and $a_{2i}$ be the
elements $p_x$ for the two endpoints $x$ of $y_i$; and let
$a_5=(X\setminus Q,\emp)$, where $Q$ is the set of these four endpoints.
These elements lie in $\Lh(G)$, a sublattice of $\Lt(G)$ with the same
bounds.

Conversely, suppose that $\theta(u)$ holds in one of the two lattices,
witnessed as above, and write $u=(A,B)$ and $a_j=(A_j,B_j)$. The five sets
$A_j$ are finite or cofinite and cover the infinite set $X$, so some
$A_{j_0}$ is cofinite, and then $B_{j_0}=\emp$. Suppose that $B\ne\emp$.
For $k\ne j_0$, $a_{j_0}\wedge a_k=u$ gives $B_k=B$, and then
$a_k>u$ gives $A_k\supsetneq A$. For distinct $k,l\ne j_0$, $a_k\wedge
a_l=u$ gives $A_k\cap A_l=A$, so the four sets $A_k\setminus A$ with
$k\ne j_0$ are nonempty and pairwise disjoint. An edge in $B$ is incident
with every vertex of every $A_k$ with $k\ne j_0$, and so with at least four
vertices, which is impossible. Hence $B=\emp$ and $u=(A,\emp)$.

Write $b_i=(E_i,F_i)$. Then $F_i\ne\emp$: otherwise $c_i\wedge b_i=0$ forces
the second coordinate of $c_i$ to be $Y$, so its first coordinate is empty,
since every vertex misses some edge, and $c_i=0$. For $j\in\{2i-1,2i\}$, a
witness $z=(Z_1,Z_2)$ to $R_u(a_j,b_i)$ satisfies $(Z_1\cup A,\emp)=a_j$ and
$(Z_1\cap A,Z_2)=b_i$. So $B_j=\emp$, $Z_2=F_i$, and
$Z_1=E_i\cup(A_j\setminus A)$, since $E_i\subseteq A$. As $a_j>u$ and
$a_{2i-1}\wedge a_{2i}=u$, the sets $A_{2i-1}\setminus A$ and
$A_{2i}\setminus A$ are nonempty and disjoint. Since $z$ is in the lattice,
an edge $y\in F_i$ is incident with a vertex in each of them, so both
endpoints of $y$ lie outside $A$. As $y$ is also incident with every vertex
of $E_i\subseteq A$, we get $E_i=\emp$. Finally $b_1\vee b_2=u$ gives
$A=E_1\cup E_2=\emp$, so $u=m$.
\end{proof}

\subsection{The implication and the pseudo-difference}\label{sec:operations}

\begin{lemma}\label{lem:ops}
For $a=(A,B)$ and $c=(C,B')$ in $\Lt(G)$, let $U=A\setminus C$ and
$F=B'\setminus B$. Then
\[
 a\to c=\bigl((X\setminus U)\cap X_F,\ F\bigr),\qquad
 a\dotminus c=\bigl(U,\ (Y\setminus F)\cap Y_U\bigr)
\]
are the largest $z\in\Lt(G)$ with $a\wedge z\le c$ and the least
$z\in\Lt(G)$ with $a\le c\vee z$, respectively. So $\Lt(G)$ is a bi-Heyting
algebra. If $a$ and $c$ are in $\Lh(G)$, so is $a\to c$; so $\Lh(G)$ is a
Heyting algebra, with the same implication. For every vertex $v$ of $G$,
$p_v\dotminus m=(\{v\},Y_v)$ and $m\wedge(p_v\dotminus m)=(\emp,Y_v)$ in
$\Lt(G)$, and in $\Lh(G)$ there is no least $z$ with $p_v\le m\vee z$, so
$\Lh(G)$ is not a co-Heyting algebra.
\end{lemma}
\begin{proof}
Let $z=(Z_1,Z_2)\in\Lt(G)$. Since $a\wedge z=(A\cap Z_1,B\cup Z_2)$, we have
$a\wedge z\le c$ if and only if $Z_1\cap U=\emp$ and $F\subseteq Z_2$. In
that case every vertex in $Z_1$ is incident with every edge in $Z_2$, hence
with every edge in $F$, so $Z_1\subseteq X_F$, and $z$ is below the pair $w$
displayed for $a\to c$. Since $c\vee z=(C\cup Z_1,B'\cap Z_2)$, we have $a\le
c\vee z$ if and only if $U\subseteq Z_1$ and $Z_2\cap F=\emp$. In that case
$Z_2\subseteq Y_{Z_1}\subseteq Y_U$, so $z$ is above the pair $w'$ displayed
for $a\dotminus c$. The pairs $w$ and $w'$ satisfy the respective conditions,
so it remains to show that they belong to $\Lt(G)$. For $w$: $F\in\cE$; the
first coordinate is finite or cofinite, since $X_F=X$ if $F=\emp$ and
$|X_F|\le2$ otherwise; and every vertex in $X_F$ is incident with every edge
in $F$. For $w'$: $U$ is finite or cofinite; $Y_U$ is $Y$ if $U=\emp$, the
set $Y_x\in\cE$ if $U=\{x\}$ (a generator if $x$ is a vertex of $G$, a
two-element set otherwise), and a set with at most one element if $U$ has at
least two elements, so $(Y\setminus F)\cap Y_U\in\cE$; and every vertex in
$U$ is incident with every edge in $Y_U$. If $a,c\in\Lh(G)$, then
$F\in\FC(Y)$, and the first coordinate of $w$ is in $\FC(X)$, so
$w\in\Lh(G)$, and it is also the largest $z\in\Lh(G)$ with $a\wedge z\le c$.

For $a=p_v=(\{v\},\emp)$ and $c=m$ we have $U=\{v\}$ and $F=\emp$, so
$p_v\dotminus m=(\{v\},Y_v)$, and its meet with $m$ is $(\emp,Y_v)$. Finally,
$z=(Z_1,Z_2)\in\Lh(G)$ satisfies $p_v\le m\vee z=(Z_1,\emp)$ if and only if
$v\in Z_1$. In that case $Z_2\subseteq Y_v$, and $Z_2$ is finite, since $Y_v$
is coinfinite and $Z_2$ is finite or cofinite. Every $(\{v\},V)$ with
$V\subseteq Y_v$ finite is such a $z$. So a least such $z$ would have a
finite second coordinate containing every finite subset of the infinite set
$Y_v$, which is impossible.
\end{proof}

On the canonical presentations, $\to$ and $\dotminus$ are computable,
uniformly in $D(G)$. Indeed, $U$ and $F$ are computed from the names of $a$
and $c$, and so are the sets $Y_U$, as described in the proof of
Lemma~\ref{lem:ops}. For $X_F$ we write $F$ as in Lemma~\ref{lem:normal};
for $\Lh(G)$, a finite $F$ has $B_0=\emp$, $W=\emp$ and $J=F$, and a cofinite
$F$ has $B_0=Y$ and $W=\emp$. The set $X_F$ is $X$ if $F=\emp$. If $F$ has $B_0=Y$, or
$B_0=\emp$ and $|W|\ge2$, then $F$ contains two edges without a common
endpoint, so $X_F=\emp$: if $B_0=Y$, take $e(v_1,w_1)$ and $e(v_2,w_2)$ for
four distinct vertices of $G$ outside $W$ that are not endpoints of edges in
$J$; if $B_0=\emp$ and $v_1\ne v_2$ are in $W$, take $e(v_1,w_1)\in Y_{v_1}$
and $e(v_2,w_2)\in Y_{v_2}$ not in $J$, with $w_1,w_2\notin\{v_1,v_2\}$, whose
endpoints $v_1,t(v_1,w_1)$ and $v_2,t(v_2,w_2)$ are four distinct vertices of
$H$. If $B_0=\emp$ and $W=\{v\}$, then $F$ contains
infinitely many edges at $v$, so $X_F=\{v\}$ if $F\subseteq Y_v$ and
$X_F=\emp$ otherwise. If $B_0=\emp$ and $W=\emp$, then $F=J$ is finite and
$X_F$ is the set of common endpoints of its edges, which are computed from
their names, uniformly in $D(G)$ (Section~\ref{sec:lattice}).

\subsection{Copies of the algebras}\label{sec:heyting-copies}

\begin{proposition}\label{prop:heycopies}
Let $\cL(G)$ be one of the following, with the canonical presentation:
$\Lh(G)$ in one of the languages $\{\wedge,\vee\}$, $\{\wedge,\vee,0,1\}$ and
$\{\wedge,\vee,\to,0,1\}$; $\Lt(G)$ in the language
$\{\wedge,\vee,{\to},\dotminus,0,1\}$; or the co-Heyting algebra
$\Lh(G)^\partial$. For an isomorphism $f\colon G\to G'$ let
$\cL(f)(A,B)=(f_H[A],f_H[B])$. Then $\cL$ has properties \textup{(A)} and
\textup{(B)} of Section~\ref{sec:transfer}, with $\bar c^{\M}=(0^{\M},1^{\M})$
for $\Lh(G)$ in the language $\{\wedge,\vee\}$ and $\bar c^{\M}$ empty in the
other cases, and every $\cL(G)$ is nontrivial.
\end{proposition}
\begin{proof}
Consider first the cases other than $\Lh(G)^\partial$. The map $f_H$ maps
finite and cofinite sets onto finite and cofinite sets, and $Y_v$ onto the
set of edges at $f(v)$ in the graph $H'$ built from $G'$, so it maps $\cE$
onto the corresponding Boolean algebra for $G'$. Since $f_H$ preserves
incidence, $\cL(f)$ is an isomorphism of lattices, and hence of the algebras.
On canonical presentations it is computable in $f\oplus D(G)\oplus D(G')$,
as $L(f)$ is, since a name of a set in $\cE$ is mapped by applying $f$ to $W$
and $f_H$ to the edges of $J$. With the computability of the canonical
presentations and of the operations, this gives (A). The automorphisms of
$\cL(G)$ are lattice automorphisms, so $\cL(G)$ is nontrivial by
Lemma~\ref{lem:nontrivial}.

For (B), let $\M$ be a copy of $\cL(G)$. Every isomorphism maps $0$ to $0$
and $1$ to $1$, and so, by Lemma~\ref{lem:bounds}, $m$ to $m$; let
$0^{\M}$, $1^{\M}$ and $m^{\M}$ be the images of $0$, $1$ and $m$ under any
isomorphism $\cL(G)\to\M$. If the language contains $0$ and $1$, then
$0^{\M}$ and $1^{\M}$ are read off from $D(\M)$. In all cases $m^{\M}$ is the
only element of $\M$ satisfying $\theta$ with $0^{\M}$ and $1^{\M}$ for $0$
and $1$, so it is found by a search for witnesses. We follow the proof of
Proposition~\ref{prop:recover} with $m^*=m^{\M}$: by \eqref{eq:R} and
Lemma~\ref{lem:sing} for $\cL(G)$, it gives the graph $G_{\M}$, the map
$\chi$ and, for each isomorphism $\phi\colon\cL(G)\to\M$, an isomorphism
$g\colon G_{\M}\to G$ such that $\phi\circ\cL(g)$ maps $p_x$ to $\chi(x)$ and
$q_y$ to $\chi(y)$ for all vertices $x$ and edges $y$ of $H_{\M}$. For
$(A,B)\in\cL(G_{\M})$, let $\eta_{\M}(A,B)$ be the element $z$ of $\M$ with
$z\vee m^*=p$ and $z\wedge m^*=q$, where $p$ and $q$ are computed as follows.
\begin{enumerate}[label=\textup{(\alph*)}]
\item If $A$ is finite, $p$ is the join of the $\chi(x)$ with $x\in A$, and
if $B$ is finite, $q$ is the meet of the $\chi(y)$ with $y\in B$, where an
empty join or meet is $m^*$.
\item If $A$ is cofinite, $p$ is the complement, in the Boolean algebra
$[m^*,1^{\M}]$, of the join $p'$ of the $\chi(x)$ with $x\notin A$, that is,
the unique $w$ with $w\vee p'=1^{\M}$ and $w\wedge p'=m^*$, found by search.
If $B$ is cofinite, $q$ is found in the same way in $[0^{\M},m^*]$.
\item For $\Lt(G)$, write $B=B_0\mathbin{\triangle}\bigcup_{v\in
W}Y_v\mathbin{\triangle}J$ as in Lemma~\ref{lem:normal}. Then $q$ is
obtained by meets, joins and complements in $[0^{\M},m^*]$, complements
being found by search, from the $\chi(y)$ with $y\in J$, the elements
$m^*\wedge(\chi(v)\dotminus m^*)$ with $v\in W$, and the element $m^*$ if
$B_0=\emp$ and $0^{\M}$ if $B_0=Y$, which stand for $B_0$ in this interval
ordered by reverse inclusion (in $[0^{\M},m^*]$ the union of second
coordinates corresponds to the meet, the intersection to the join, and the
complement to the complement); when $W$ and $J$ are empty, $q$ is this
element.
\end{enumerate}
The isomorphism $\phi\circ\cL(g)$ maps $m$ to $m^*$, $p_x$ to $\chi(x)$ and
$q_y$ to $\chi(y)$, and it preserves joins, meets, complements in intervals
and, for $\Lt(G)$, the pseudo-difference. By Lemma~\ref{lem:ops},
$m\wedge(p_v\dotminus m)=(\emp,Y_v)$. So $\phi\circ\cL(g)$ maps $(A,\emp)$ to
$p$ and $(\emp,B)$ to $q$, hence $(A,B)$ to the element $z$ above, which is
unique by \eqref{eq:R}. So the search succeeds and
$\eta_{\M}=\phi\circ\cL(g)$. The set $V_{\M}$ is decided as in the proof of
Proposition~\ref{prop:recover}: an element $p>m^*$ whose preimage $(A,\emp)$
has $A$ cofinite has elements strictly between $m^*$ and $p$, as in the case
$|A|\ge2$, and it does not satisfy $\sigma_X$. For $\M=\cL(G)$, the names of
$0$, $1$ and $m$ are computable. This proves (B).

The copies of $\Lh(G)^\partial$ are obtained from the copies of the Heyting
algebra $\Lh(G)$ by renaming the symbols and exchanging the arguments of
$\to$; the atomic diagrams of corresponding copies compute each other
uniformly, and the isomorphisms between copies are the same maps. So (A),
(B) and nontriviality for $\Lh(G)^\partial$ follow from those for the
Heyting algebra $\Lh(G)$, with the same maps $\cL(f)$ and $\eta_{\M}$ and the
same elements $p_v$; for nontriviality note that the automorphisms of
$\Lh(G)^\partial$ are those of $\Lh(G)$, which preserve the order of
$\Lh(G)$.
\end{proof}

\begin{proof}[Proof of Theorem~\ref{thm:heyting}]
By Lemma~\ref{lem:ops} and the description of the canonical presentations,
$\Lh(G)$ is a Heyting algebra and $\Lt(G)$ is a bi-Heyting algebra, both
computable together with their operations, uniformly in $D(G)$, and $\Lh(G)$
is a sublattice of $\Lt(G)$ with the same bounds. Statement (i) follows from
Propositions~\ref{prop:heycopies} and \ref{prop:transfer}(i), and statement
(ii) from Propositions~\ref{prop:heycopies} and \ref{prop:transfer}(iii). By
Propositions~\ref{prop:heycopies} and \ref{prop:transfer}(ii), the classes
of bounded distributive lattices, in both languages, of Heyting algebras, of
co-Heyting algebras and of bi-Heyting algebras are HKSS-complete, using
$\Lh(G)$, $\Lh(G)^\partial$ and $\Lt(G)$. Finally, let $\cA$ be a structure
with universe $\omega$ in a computable language $\tau$. By
Theorem~\ref{thm:graphs}, Propositions~\ref{prop:heycopies} and
\ref{prop:transfer}(iii) and Lemma~\ref{lem:trans}, $\cA$ is effectively
bi-interpretable with the Heyting algebra $\Lh(G_{\cA})$, the co-Heyting
algebra $\Lh(G_{\cA})^\partial$ and the bi-Heyting algebra $\Lt(G_{\cA})$,
by formulas depending only on $\tau$. This proves the three statements about
universality.
\end{proof}

\begin{remark}\label{rem:parts}
Let $G$ be computable. By Theorem~\ref{thm:heyting}(i), $\Lh(G)$, in the
language $\{\wedge,\vee\}$, has the same $\dd$-computable dimension as $G$
for every $\dd$, and it is relatively $\Delta^0_\alpha$-categorical if and
only if $G$ is. On the other hand, the intervals $[m,1]$ and $[0,m]$ of
$\Lh(G)$ are isomorphic to $\FC(X)$ and to $\FC(Y)$ ordered by reverse
inclusion. Since $X$ and $Y$ are countably infinite, both are isomorphic to
$\FC(\omega)$, whatever $G$ is: a bijection from $X$ onto $\omega$ induces an
isomorphism from $\FC(X)$ onto $\FC(\omega)$, and $B\mapsto Y\setminus B$ is
an isomorphism from $\FC(Y)$ ordered by reverse inclusion onto $\FC(Y)$.
These Boolean algebras have infinitely many atoms, so they have computable
dimension $\omega$ \cite[Theorem~12.13]{AK}. For the complete graph $K_\omega$ on
$\omega$, $\Lh(K_\omega)$ is relatively $\Delta^0_1$-categorical, so it has
computable dimension $1$, while for a computable graph $G$ of computable
dimension $2$, such as the graph in the proof of
Corollary~\ref{cor:turetsky}(ii), $\Lh(G)$ has computable dimension $2$. So
the computable dimension of $\Lh(G)$ is not determined by the isomorphism
types of these two intervals.
\end{remark}

\begin{proof}[Proof of Corollary~\ref{cor:heyting}]
For the class of co-Heyting algebras let $\cL(G)=\Lh(G)^\partial$, and for
the other classes let $\cL(G)$ be $\Lh(G)$ or $\Lt(G)$ in the corresponding
language. By Proposition~\ref{prop:heycopies}, $\cL$ has properties (A) and
(B), and every $\cL(G)$ is nontrivial, so Section~\ref{sec:corollaries}
applies to $\cL$.

(i) Let $\cA$ be a computable structure. If $\cA$ is finite, let $G$ be the
complete graph on $\omega$; all isomorphisms between copies of a finite
structure are computable, and every bijection between two copies of $G$ is
an isomorphism, so $\dim_{\dd}(G)=\dim_{\dd}(\cA)=1$ for every degree $\dd$,
and both are relatively $\Delta^0_\alpha$-categorical for every $\alpha$; by
Proposition~\ref{prop:transfer}(i) the same holds for $\cL(G)$. Otherwise
\eqref{eq:chain} gives the statement for $\cL(G)$, with $G$ a computable
copy of $G_{\cA}$. The categoricity spectrum of a computable structure is
the set of degrees $\dd$ with $\dim_{\dd}=1$, so $\cL(G)$ and $\cA$ have the
same categoricity spectrum. The same argument with $L(G)$ gives (i) for the
class of distributive lattices in which every interval is finite.

(ii) and (iii) The proofs of Corollaries~\ref{cor:turetsky},
\ref{cor:delta} and \ref{cor:index} in Section~\ref{sec:corollaries} apply
to $\cL$. For (iii) note that each class $K$ is axiomatized by finitely many
first-order sentences: the axioms of bounded distributive lattices and, for
Heyting algebras, $\forall a\,\forall c\,\forall z\,(a\wedge z\le
c\leftrightarrow z\le a\to c)$, and similarly for the other classes.
\end{proof}

\begin{proof}[Proof of Corollary~\ref{cor:spectra}]
For the class of distributive lattices in which every interval is finite let
$\cL(G)=L(G)$, and for the other classes let $\cL(G)$ be as in the proof of
Corollary~\ref{cor:heyting}. In each case $\cL$ has properties (A) and (B)
and every $\cL(G)$ is nontrivial.

Suppose first that $\cA$ is nontrivial. A finite structure is trivial, since
only the identity fixes all its elements, so $\cA$ is infinite, and we may
assume that its universe is $\omega$. Let $G=G_{\cA}$ be the infinite graph
of Theorem~\ref{thm:graphs}. Since $\cA$ and $G$ are effectively
bi-interpretable, Lemma~\ref{lem:ebi}(i) shows that a
set computes a copy of $\cA$ if and only if it computes a copy of $G$. By
Proposition~\ref{prop:transfer}(i), which does not need $G$ to be
nontrivial for this, a set computes a copy of $G$ if and only if it computes
a copy of $\cL(G)$. So $\cA$ and $\cL(G)$ have copies computable in the same
sets. Both are nontrivial, so by Knight's theorem
(Section~\ref{sec:copies}), $\DgSp(\cA)$ and $\DgSp(\cL(G))$ are both the set
of degrees of these sets, and they are equal.

Suppose now that $\cA$ is trivial and that its language is finite. By
Section~\ref{sec:copies} we may assume that the language is relational. Let
$\cA'$ be a copy of $\cA$. It is trivial, so there is a finite set
$F\subseteq\cA'$ such that every permutation of $\cA'$ that fixes $F$
pointwise is an automorphism of $\cA'$. Let $\bar a$ and $\bar b$ be tuples
of length $k$ in $\cA'$ such that $a_i=a_j\Leftrightarrow b_i=b_j$ and
$a_i=c\Leftrightarrow b_i=c$ for all $i,j\le k$ and $c\in F$. Then
$a_i\mapsto b_i$ is a well-defined bijection from
$\{a_1,\dots,a_k\}\setminus F$ onto $\{b_1,\dots,b_k\}\setminus F$. It
extends to a permutation of $\cA'\setminus F$, since these two finite sets
have the same number of elements, and together with the identity on $F$ this
permutation is an automorphism of $\cA'$ that maps $\bar a$ to $\bar b$. So
$\bar a$ and $\bar b$ satisfy the same atomic formulas. There are only
finitely many relation symbols, and for each $k$ only finitely many
possibilities for the equalities above. So $D(\cA')$ is computable from $F$
and the finite table that lists, for each relation symbol $R$ and each
possibility for these equalities with $k$ the arity of $R$, whether $R$
holds of the tuples with these equalities. Hence every copy of $\cA$ is
computable, and $\DgSp(\cA)=\{\mathbf 0\}$. Let $\cB$ be the two-element
chain $0<1$ in the language of $K$, where $a\to c=1$ and $a\dotminus c=0$
if $a\le c$, and $a\to c=0$ and $a\dotminus c=1$ otherwise. Then $\cB\in K$,
and $\DgSp(\cB)=\{\mathbf 0\}$, since $\cB$ is finite and its language is
finite.
\end{proof}

\begin{remark}\label{rem:spectra}
(a) Every infinite distributive lattice $\cD$ is nontrivial. Indeed, let
$F\subseteq\cD$ be finite, and suppose that every permutation of $\cD$ that
fixes $F$ pointwise is an automorphism. Distinct elements outside $F$ are
incomparable, since their transposition fixes $F$ pointwise, so it is an
automorphism, and an automorphism cannot reverse a strict inequality. For
distinct $a,b\notin F$, the element $a\wedge b$ is comparable with $a$ and,
as $a$ and $b$ are incomparable, different from $a$; so it lies in $F$. For
any distinct $a',b'\notin F$, there is a permutation that fixes $F$ pointwise
and maps $a$ to $a'$ and $b$ to $b'$, as in the proof of
Corollary~\ref{cor:spectra}, and it shows that $a'\wedge b'=a\wedge b$. The
same holds for joins. So there are $l,u\in F$
with $a\wedge b=l$ and $a\vee b=u$ for all distinct $a,b\notin F$. For three
distinct elements $a,b,c\notin F$, distributivity gives
$a=a\wedge u=a\wedge(b\vee c)=(a\wedge b)\vee(a\wedge c)=l$, which is
impossible, since $l\in F$. The automorphisms of the members of the classes
in Corollary~\ref{cor:heyting} are automorphisms of their lattice reducts, so
the infinite members of these classes are nontrivial as well. By Knight's
theorem, the degree spectrum of a nontrivial structure is closed upwards.
Hence $\{\mathbf 0\}$, the degree spectrum of the infinite pure set, which is
trivial, is the degree spectrum of no infinite member of the classes $K$ of
Corollary~\ref{cor:spectra}.

(b) Let $Z$ be a noncomputable set of degree $\dd$, and let $\cA_Z$ be the
structure with universe $\omega$ in the language with unary relation symbols
$P_n$, $n\in\omega$, in which $P_n$ holds of every element if $n\in Z$ and
of no element otherwise. Every permutation of $\omega$ is an automorphism of
$\cA_Z$, so $\cA_Z$ is trivial. For every copy $\cB$ of $\cA_Z$, an atomic
sentence $P_n(c)$ is in $D(\cB)$ if and only if $n\in Z$, so
$D(\cB)\equiv_T Z$, and $\DgSp(\cA_Z)=\{\dd\}$. No structure $\cB$ in a
finite language has degree spectrum $\{\dd\}$: if $\cB$ is trivial, then
$\DgSp(\cB)=\{\mathbf 0\}$ by the proof of Corollary~\ref{cor:spectra}, and
if $\cB$ is nontrivial, then $\DgSp(\cB)$ is closed upwards, so it contains
$\dd'$ if it contains $\dd$.
\end{remark}

\section{The language of lattices}\label{sec:pure}

In this section we prove Theorem~\ref{thm:ebi}. Its parts (i) and (ii) follow
from Section~\ref{sec:transfer}; part (iii) concerns the language
$\{\wedge,\vee\}$ without constants.

Every finitely generated sublattice of a distributive lattice is finite:
every element of the sublattice generated by a finite set $F$ is a join of
meets of nonempty subsets of $F$. For a finite distributive lattice $E$, let
$\cJ(E)$ be the poset of its join-irreducible elements; the least element of
$E$ is not join-irreducible. By Birkhoff's representation theorem \cite{Bir}
(see \cite[Chapter~5]{DP}), the map $c\mapsto\{j\in\cJ(E):j\le c\}$ is an
isomorphism from $E$ onto the lattice of down-sets of $\cJ(E)$, ordered by
inclusion. In particular, every finite distributive lattice embeds into the
lattice of subsets of a finite set; and the lattice of subsets of a
$k$-element set, $k\ge1$, embeds into that of every larger finite set, by
sending a set of blocks of a partition into $k$ nonempty blocks to its
union.

\begin{remark}\label{rem:noexist}
No $\sig$ formula without parameters in the language $\{\wedge,\vee\}$
defines $\{m\}$ in $L(G)$. Indeed, for every $k\ge1$ there are $x\in X$ and
$A\subseteq X\setminus\{x\}$ with $|A|=k$, and the interval
$[p_x,(\{x\}\cup A,\emp)]$ is isomorphic to the lattice of subsets of $A$ and
lies above $m$. If a disjunct $\exists\bar y\,\xi(u,\bar y)$, with $\xi$
quantifier-free, holds of $m$ with witnesses $\bar e$, then the finite
distributive sublattice generated by $m$ and $\bar e$ embeds into one of
these intervals, and the image of $m$, which is above $m$, satisfies the
disjunct. This concerns $L(G)$ only. The statement about all distributive
lattices in the language $\{\wedge,\vee\}$ is Theorem~\ref{thm:ebi}(iii),
which needs the next lemma.
\end{remark}

\begin{lemma}\label{lem:cubes}
If a distributive lattice $\cD$ has automorphisms of arbitrarily large prime
orders, then every nonempty subset of $\cD$ that is $\sig$-definable without
parameters contains two elements $d<d'$.
\end{lemma}
\begin{proof}
Let $\gamma$ be an automorphism of $\cD$ of prime order $\ell$, and let
$b\in\cD$ with $\gamma(b)\ne b$. The orbit of $b$ under $\gamma$ generates a
finite distributive sublattice $E$, which $\gamma$ maps onto itself, moving
$b$. The restriction of $\gamma$ to $E$ permutes $\cJ(E)$, and it moves some
$j\in\cJ(E)$, since every element of $E$ is the join of the elements of
$\cJ(E)$ below it. As $\ell$ is prime, the orbit $T$ of $j$ has $\ell$
elements. It is an antichain: if $j<\gamma^s(j)$, then
$j<\gamma^s(j)<\gamma^{2s}(j)<\dots<\gamma^{\ell s}(j)=j$. Hence the down-sets of
$\cJ(E)$ between $({\downarrow}T)\setminus T$ and ${\downarrow}T$ are the sets
$(({\downarrow}T)\setminus T)\cup T'$ with $T'\subseteq T$, and this interval
of the lattice of down-sets is isomorphic to the lattice of subsets of $T$.
Since $\ell$ can be arbitrarily large, $\cD$ has, for every $k\ge1$, a sublattice
isomorphic to the lattice of subsets of a $k$-element set.

Now let a $\sig$ formula without parameters hold of some element of $\cD$,
and let $\exists\bar y\,\xi(u,\bar y)$, with $\xi$ quantifier-free, be a
disjunct that holds of $d$ with witnesses $\bar e$. The sublattice $E'$
generated by $d$ and $\bar e$ is finite and distributive, and so is
$E'\times\{0,1\}$, where $\{0,1\}$ is the two-element chain. By Birkhoff's
theorem, $E'\times\{0,1\}$ embeds into the lattice of subsets of a finite set,
and hence into $\cD$; let $\iota$ be such an embedding. For $i=0,1$ the map
$c\mapsto\iota(c,i)$ is an embedding of $E'$ into $\cD$, so $\xi$ holds of
$\iota(d,i)$ and $\iota(\bar e,i)$. So the formula holds of $\iota(d,0)$ and
of $\iota(d,1)$, and $\iota(d,0)<\iota(d,1)$.
\end{proof}

\begin{proof}[Proof of Theorem~\ref{thm:ebi}]
(i) By Section~\ref{sec:transfer}, $(L(G),m)$ has properties (A) and (B) with
$\bar c^{\M}$ empty, and it is nontrivial by Lemma~\ref{lem:nontrivial}. So
(i) holds by Proposition~\ref{prop:transfer}(iii).

(ii) The canonical presentation of $\Lh(G)$ is computable uniformly in
$D(G)$, and by Proposition~\ref{prop:heycopies}, $(\Lh(G),0,1)$ has
properties (A) and (B) with $\bar c^{\M}$ empty and is nontrivial. So (ii)
holds by Proposition~\ref{prop:transfer}(iii).

Together with Theorem~\ref{thm:graphs} and Lemma~\ref{lem:trans}, (i) and
(ii) show that every structure $\cA$ with universe $\omega$ in a computable
language $\tau$ is effectively bi-interpretable with $(L(G_{\cA}),m)$ and with
$(\Lh(G_{\cA}),0,1)$, by formulas depending only on $\tau$. This proves the
two positive statements about universality.

(iii) Suppose that a distributive lattice $\cD$ in the language
$\{\wedge,\vee\}$ is effectively bi-interpretable with the infinite pure set
$\cS$. Let $\Gamma$ be the interpretation of $\cS$ in $\cD$ and $\Theta$ the
interpretation of $\cD$ in $\cS$; the same formulas define interpretations in
every structure isomorphic to $\cD$, respectively $\cS$. Put
$\cP=\Gamma(\cD)$, an infinite pure set, and let
\[
 \kappa\colon\Theta(\cP)\longrightarrow\cD,\qquad
 \kappa'\colon\Gamma(\Theta(\cP))\longrightarrow\cP
\]
be the composition isomorphisms. The graph of $\kappa$ is $\del$-definable in
$\cD$, and the graph of $\kappa'$ is defined in $\cP$ by the formulas that define
the composition isomorphism for $\cS$. Every permutation $\pi$ of $\cP$ is an
automorphism of $\cP$, so it preserves the domain, the equivalence relation
and the relations of $\Theta$, which are defined without parameters. Hence
$\pi$ induces an automorphism $\Theta(\pi)$ of $\Theta(\cP)$, and
$\Theta(\pi)$ induces an automorphism $\Gamma(\Theta(\pi))$ of
$\Gamma(\Theta(\cP))$. Since the graph of $\kappa'$ is defined in $\cP$ without
parameters,
\[
 \kappa'\circ\Gamma(\Theta(\pi))=\pi\circ\kappa'.
\]
If $\Theta(\pi)$ is the identity, then so is $\Gamma(\Theta(\pi))$, and since
$\kappa'$ is onto, $\pi$ is the identity. So
$\pi\mapsto\kappa\circ\Theta(\pi)\circ\kappa^{-1}$ is an injective homomorphism
from the group of permutations of $\cP$ into the automorphism group of $\cD$.
In particular, for every prime $\ell$, the image of a cycle of length $\ell$
is an automorphism of $\cD$ of order $\ell$.

Fix a tuple $\bar a=(a_1,\dots,a_n)$ of elements of $\cP$ in the domain
$\Dom_\Theta$ of $\Theta$ in $\cP$, and let
\[
 T=\{\kappa([\bar b]):\bar b\in\cP^n,\ b_i=b_j\Leftrightarrow a_i=a_j
 \text{ for all }i,j\le n\},
\]
where $[\bar b]$ is the element of $\Theta(\cP)$ represented by $\bar b$.
Every such $\bar b$ is the image of $\bar a$ under a permutation of $\cP$, so
it lies in $\Dom_\Theta$, and $T$ is nonempty. The set $T$ is
$\sig$-definable in $\cD$ without parameters: $d\in T$ if and only if there
are tuples $\bar c_1,\dots,\bar c_n\in\Dom_\Gamma$ whose classes satisfy
$[\bar c_i]=[\bar c_j]$ exactly when $a_i=a_j$, and such that the graph of
$\kappa$ contains the pair formed by $([\bar c_1],\dots,[\bar c_n])$ and $d$;
the disjunction over the lengths of the $\bar c_i$ is effective. For $\bar b$
and $\bar b'$ as in the definition of $T$, there is a permutation $\pi$ of
$\cP$ with finite support such that $\pi(\bar b)=\bar b'$. Then
$\gamma=\kappa\circ\Theta(\pi)\circ\kappa^{-1}$ is an automorphism of $\cD$ of
some finite order $s$, and $\gamma(\kappa([\bar b]))=\kappa([\bar b'])$. If
$\kappa([\bar b])<\kappa([\bar b'])$, then
$\kappa([\bar b])<\gamma(\kappa([\bar b]))<\dots<\gamma^s(\kappa([\bar
b]))=\kappa([\bar b])$, which is impossible. So $T$ is an antichain,
contradicting Lemma~\ref{lem:cubes}. Hence the class of distributive lattices
in the language $\{\wedge,\vee\}$ is not universal for effective
bi-interpretability.
\end{proof}
\section{The first-order theory}\label{sec:further}

A structure $\cA$ \emph{interprets} the standard
model $(\mathbb N,+,\cdot)$ of arithmetic \emph{without parameters} if there
are first-order formulas without parameters that define in $\cA$ a set $D_0$ of
elements, an equivalence relation $\approx$ on $D_0$ and two ternary relations
on $D_0$, such that $D_0/{\approx}$ with the induced relations is isomorphic to
$\mathbb N$ with the graphs of $+$ and $\cdot$. Then, for every sentence
$\varphi$ of arithmetic, a sentence $\varphi^*$ of the language of $\cA$,
computable from $\varphi$ and the formulas, satisfies
$(\mathbb N,+,\cdot)\models\varphi$ if and only if $\cA\models\varphi^*$.

\begin{proposition}\label{prop:arithmetic}
Let $G$ be a countably infinite graph. Each of the lattices $L(G)$, $\Lh(G)$
and $\Lt(G)$, in the language $\{\wedge,\vee\}$, interprets
$(\mathbb N,+,\cdot)$ without parameters, by formulas that do not depend on
$G$. Consequently, if $G$ is computable, then the theory of each of these
structures, in each language used for it in this paper, and the complete
diagram of each of its computable copies, have degree $\mathbf
0^{(\omega)}$. In particular, none of these structures has a decidable copy.
\end{proposition}
\begin{proof}
Let $\cL(G)$ be one of the three lattices. We first define $m$. In $L(G)$, by
Lemma~\ref{lem:point}, $m$ is the only element $u$ such that all intervals
$[a,u]$ and $[u,b]$ are Boolean algebras. These intervals are distributive,
so they are Boolean algebras if and only if each of their elements has a
complement in them, and this is expressed by a first-order formula. In
$\Lh(G)$ and $\Lt(G)$ the least and the greatest elements are defined by
first-order formulas, and with them the formula $\theta$ defines $m$
(Lemma~\ref{lem:bounds}). Then $\sigma_X$, $\sigma_Y$ and $R_m$ define the
elements $p_x$, the elements $q_y$ and the incidence between them
(Lemma~\ref{lem:sing} and \eqref{eq:R}, which hold in all three lattices by
Section~\ref{sec:hatlattices}). By Lemma~\ref{lem:H}(i), the formula
$\sigma_V(p)$ saying that $\sigma_X(p)$ holds and that $R_m(p,q)$ holds for
three distinct $q$ satisfying $\sigma_Y$ defines the set of the $p_v$ for the
vertices $v$ of $G$.

Let $\delta(s)$ say that $m\le s$ and that every $p\le s$ satisfying
$\sigma_X$ satisfies $\sigma_V$. Since $p_x\le(A,\emp)$ if and only if $x\in A$,
$\delta(s)$ holds if and only if $s=(A,\emp)$ for a finite set $A$ of vertices
of $G$; in $\Lh(G)$ and $\Lt(G)$ a cofinite set $A$ contains internal
vertices. For such $s=(A,\emp)$ and $s'=(A',\emp)$ we have
$s\wedge s'=(A\cap A',\emp)$ and $s\vee s'=(A\cup A',\emp)$, and we say that
$v\in s$ if $p_v\le s$.

For $q\le m$ and distinct vertices $v,w$ of $G$, let $\zeta(q,p_v,p_w)$ say
that there is a path of length $2$ or $3$ from $p_v$ to $p_w$ in the
incidence structure defined by $\sigma_X$, $\sigma_Y$ and $R_m$ all of whose
edge elements $q_y$ satisfy $q\le q_y$. If $q=(\emp,B)$, then $q\le q_y$ if
and only if $y\in B$; so, by Lemma~\ref{lem:H}(iv), $\zeta(q,p_v,p_w)$ holds if
and only if all edges of $P(v,w)$ are in $B$. The paths $P(v,w)$ for
distinct sets $\{v,w\}$ have no edge in common. So, for every finite set $R$
of two-element sets of vertices of $G$, the element $q_R=(\emp,B_R)$, where
$B_R$ is the set of edges of the paths $P(v,w)$ with $\{v,w\}\in R$, belongs
to $L(G)\subseteq\Lh(G)\subseteq\Lt(G)$, and $\zeta(q_R,p_v,p_w)$ holds if and
only if $\{v,w\}\in R$. Hence, for $s$ and $s'$ satisfying $\delta$ with
$s\wedge s'=m$, every relation between the elements of $s$ and those of $s'$
is of the form $\{(v,w):v\in s,\ w\in s',\ \zeta(q,p_v,p_w)\}$ for some
$q\le m$, and first-order formulas say that this relation is the graph of a
function from $s$ to $s'$, or of a bijection.

Now let $D_0$ be defined by $\delta$, and let $s\approx t$ say that there are
$r$ satisfying $\delta$ with $r\wedge s=r\wedge t=m$ and $q,q'\le m$ that
define bijections between $s$ and $r$ and between $t$ and $r$. Since $G$ is
infinite, $s\approx t$ holds if and only if $s$ and $t$ have the same number
of elements. Let $\varepsilon_+(s,t,u)$ say that there are $s'$ and $t'$
satisfying $\delta$ with $s'\wedge t'=m$, $s'\vee t'=u$, $s\approx s'$ and
$t\approx t'$; it holds if and only if $|u|=|s|+|t|$. Let
$\varepsilon_\cdot(s,t,u)$ say that there
are $s'$, $t'$ and $u'$ satisfying $\delta$, with pairwise meets $m$, such
that $s\approx s'$, $t\approx t'$ and $u\approx u'$, and $q_1,q_2\le m$
defining functions $f_1\colon u'\to s'$ and $f_2\colon u'\to t'$ such that
for all $v\in s'$ and $w\in t'$ there is exactly one $c\in u'$ with
$f_1(c)=v$ and $f_2(c)=w$. Then $c\mapsto(f_1(c),f_2(c))$ is a bijection from
$u'$ onto $s'\times t'$, so $|u|=|s|\cdot|t|$; conversely, if
$|u|=|s|\cdot|t|$, such elements exist by the previous paragraph. This
includes the case that $s$ or $t$ is $m$, in which $u'$ must be $m$. So
$s\mapsto|s|$ induces an isomorphism from $D_0/{\approx}$, with the relations
defined by $\varepsilon_+$ and $\varepsilon_\cdot$, onto $\mathbb N$ with the
graphs of $+$ and
$\cdot$. No formula depends on $G$.

For the degrees, let $G$ be computable. A first-order formula $\varphi_n(x)$
that defines $\emp^{(n)}$ in $(\mathbb N,+,\cdot)$ can be found uniformly in
$n$. Indeed, let $\varphi_0(x)$ be $x\ne x$. As in the proof of Post's
theorem \cite[Theorem~4.2.2]{Soa}, $x\in\emp^{(n+1)}$ if and only if there are
a string $\tau\prec\emp^{(n)}$ and a number $k$ with
$x\in W^{\tau}_{x,k}$. The relation $x\in W^{\tau}_{x,k}$ and the
relations giving the length and the values of the string coded by $\tau$
are computable, so they are defined in $(\mathbb N,+,\cdot)$ by fixed
formulas \cite[Theorem~3.18]{AK}, where the constant $0$ and the successor
function of the language used in \cite{AK} are replaced by their definitions
in $(\mathbb N,+,\cdot)$ without parameters; with these, $\varphi_{n+1}$ is obtained from
$\varphi_n$ by a fixed construction. Every number is defined in
$(\mathbb N,+,\cdot)$ by a formula computable from it. Hence the theory of
$(\mathbb N,+,\cdot)$ computes $\emp^{(\omega)}$, and so
does the theory of $\cL(G)$ in any language containing $\wedge$ and $\vee$, by
the translation $\varphi\mapsto\varphi^*$. Conversely, let $\M$ be a
computable copy of $\cL(G)$ in one of the languages used for it in this paper.
The set of prenex $\Sigma_n$ formulas with parameters that are true in $\M$
is $\Sigma^0_n$, uniformly in $n$ \cite[Theorem~3.19]{AK}, so by Post's
theorem it is computable in $\emp^{(n)}$, uniformly in $n$. Since every
formula can be put in prenex form effectively, the complete diagram of $\M$
\cite[Section~3.6]{AK} is computable in $\emp^{(\omega)}$. It computes the
theory of $\cL(G)$, so both have degree $\mathbf 0^{(\omega)}$. A decidable copy,
that is, a copy with computable complete diagram \cite[Section~3.14]{AK},
would make the theory computable.
\end{proof}

\section*{Acknowledgements}

The authors acknowledge the use of OpenAI's ChatGPT (GPT-6.3 Astra) in the preparation of this manuscript. Specifically, the model generated the initial proofs of the main results and assisted in drafting the exposition. The authors also acknowledge the use of Anthropic's Claude (Claude Opus 5.5), which rewrote the manuscript over several revisions. The authors take full responsibility for the accuracy and integrity of the final paper.


\begin{thebibliography}{99}
\bibitem{AK}
C.~J. Ash and J.~F. Knight, \emph{Computable structures and the
hyperarithmetical hierarchy}, Studies in Logic and the Foundations of
Mathematics, vol.~144, North-Holland, Amsterdam, 2000.
\bibitem{AKMS}
C.~J. Ash, J.~F. Knight, M. Manasse, and T. Slaman, \emph{Generic copies of
countable structures}, Ann. Pure Appl. Logic \textbf{42} (1989), no.~3, 195--205.
\bibitem{Baz17}
N.~A. Bazhenov, \emph{Effective categoricity for distributive lattices and
Heyting algebras}, Lobachevskii J. Math. \textbf{38} (2017), no.~4, 600--614.
\bibitem{BazICLA}
N.~A. Bazhenov, \emph{On computability-theoretic properties of Heyting
algebras}, in: Proceedings of the 9th Indian Conference on Logic and its
Applications (ICLA 2021), 2021, pp.~25--29.
\bibitem{BazSEMR}
N. Bazhenov, \emph{HKSS-completeness of modal algebras}, Sib. Elektron.
Mat. Izv. \textbf{18} (2021), no.~2, 923--930.
\bibitem{BazJLLI}
N.~A. Bazhenov, \emph{Computable Heyting algebras with distinguished atoms
and coatoms}, J. Logic Lang. Inf. \textbf{32} (2023), no.~1, 3--18.
\bibitem{BFKM}
N.~A. Bazhenov, A.~N. Frolov, I.~Sh. Kalimullin, and A.~G. Melnikov,
\emph{Computability of distributive lattices}, Siberian Math. J. \textbf{58}
(2017), no.~6, 959--970.
\bibitem{BKS}
N.~A. Bazhenov, I.~Sh. Kalimullin, and M.~V. Schwidefsky, \emph{An effective
version of the Stone duality}, preprint (2026),
\href{https://arxiv.org/abs/2604.04492v1}{\mbox{arXiv:2604.04492v1}}.
\bibitem{BMY}
N. Bazhenov, M. Mustafa, and M. Yamaleev, \emph{Computable isomorphisms of
distributive lattices}, in: Theory and Applications of Models of Computation
(TAMC 2019), Lecture Notes in Comput. Sci., vol.~11436, Springer, 2019,
pp.~28--41.
\bibitem{Bir}
G. Birkhoff, \emph{Rings of sets}, Duke Math. J. \textbf{3} (1937), no.~3,
443--454.
\bibitem{OWR}
V. Brattka, N. Greenberg, I. Kalimullin, and M. Soskova (organizers),
\emph{Computability Theory}, Oberwolfach Rep. \textbf{18} (2021), no.~2,
1149--1190 (Report No.~21/2021).
\bibitem{Chi}
J. Chisholm, \emph{Effective model theory vs.\ recursive model theory},
J. Symbolic Logic \textbf{55} (1990), no.~3, 1168--1191.
\bibitem{DP}
B.~A. Davey and H.~A. Priestley, \emph{Introduction to lattices and order},
2nd ed., Cambridge University Press, Cambridge, 2002.
\bibitem{DKLLMT}
R.~G. Downey, A.~M. Kach, S. Lempp, A.~E.~M. Lewis-Pye, A. Montalb\'an,
and D.~D. Turetsky, \emph{The complexity of computable categoricity},
Adv. Math. \textbf{268} (2015), 423--466.
\bibitem{FKM}
E.~B. Fokina, I. Kalimullin, and R. Miller, \emph{Degrees of categoricity of
computable structures}, Arch. Math. Logic \textbf{49} (2010), no.~1, 51--67.
\bibitem{Gon}
S.~S. Goncharov,
\emph{Problem of the number of non-self-equivalent constructivizations},
Algebra and Logic \textbf{19} (1980), no.~6, 401--414.
\bibitem{GHKMMS}
S.~S. Goncharov, V.~S. Harizanov, J.~F. Knight, C.~F.~D. McCoy, R.~G. Miller,
and R. Solomon, \emph{Enumerations in computable structure theory}, Ann. Pure
Appl. Logic \textbf{136} (2005), no.~3, 219--246.
\bibitem{HTHo}
M. Harrison-Trainor and M.-C. Ho, \emph{Finitely generated groups are
universal among finitely generated structures}, Ann. Pure Appl. Logic
\textbf{172} (2021), no.~1, 102855.
\bibitem{HTMM}
M. Harrison-Trainor, A. Melnikov, R. Miller, and A. Montalb\'an,
\emph{Computable functors and effective interpretability}, J. Symbolic Logic
\textbf{82} (2017), no.~1, 77--97.
\bibitem{HKSS}
D.~R. Hirschfeldt, B. Khoussainov, R.~A. Shore, and A.~M. Slinko,
\emph{Degree spectra and computable dimensions in algebraic structures},
Ann. Pure Appl. Logic \textbf{115} (2002), no.~1--3, 71--113.
\bibitem{KSF}
I.~Sh. Kalimullin, V.~L. Selivanov, and A.~N. Frolov, \emph{Degree spectra of
structures}, J. Math. Sci. (N.Y.) \textbf{256} (2021), no.~2, 143--159;
Russian original: Itogi Nauki i Tekhniki. Sovrem. Mat. Prilozh. Temat. Obz.
\textbf{158} (2018), 23--39.
\bibitem{LMMS}
S. Lempp, C. McCoy, R. Miller, and R. Solomon, \emph{Computable categoricity
of trees of finite height}, J. Symbolic Logic \textbf{70} (2005), no.~1, 151--215.
\bibitem{Mel}
A.~G. Melnikov, \emph{Categoricity and non-universality of computable
abelian groups}, preprint (2026),
\href{https://arxiv.org/abs/2612.25881v1}{\mbox{arXiv:2612.25881v1}}.
\bibitem{MN}
A.~G. Melnikov and K.~M. Ng, \emph{Computable torsion abelian groups}, Adv.
Math. \textbf{325} (2018), 864--907.
\bibitem{Mil}
R. Miller, \emph{The computable dimension of trees of infinite height},
J. Symbolic Logic \textbf{70} (2005), no.~1, 111--141.
\bibitem{MPSS}
R. Miller, B. Poonen, H. Schoutens, and A. Shlapentokh, \emph{A computable
functor from graphs to fields}, J. Symbolic Logic \textbf{83} (2018), no.~1,
326--348.
\bibitem{Mon}
A. Montalb\'an, \emph{Computability theoretic classifications for classes of
structures}, in: Proceedings of the International Congress of Mathematicians
(Seoul 2014), Vol.~II, 2014, pp.~79--101.
\bibitem{MonB}
A. Montalb\'an, \emph{Computable structure theory: Within the arithmetic},
draft of Part~1, 25 June 2019,
\href{https://math.berkeley.edu/~antonio/CSTpart1.pdf}{\mbox{math.berkeley.edu/\textasciitilde antonio/CSTpart1.pdf}};
published in Perspectives in Logic, Cambridge University Press and
Association for Symbolic Logic, 2021.
\bibitem{Nies}
A. Nies, \emph{Undecidable fragments of elementary theories}, Algebra
Universalis \textbf{35} (1996), no.~1, 8--33.
\bibitem{Rau71}
C. Rauszer, \emph{Representation theorems for semi-Boolean algebras.~I,
II}, Bull. Acad. Polon. Sci. S\'er. Sci. Math. Astronom. Phys. \textbf{19}
(1971), 881--887 and 889--892.
\bibitem{Rau}
C. Rauszer, \emph{Semi-Boolean algebras and their applications to
intuitionistic logic with dual operations}, Fund. Math. \textbf{83} (1974),
no.~3, 219--249, \href{https://doi.org/10.4064/fm-83-3-219-249}{doi:10.4064/fm-83-3-219-249}.
\bibitem{RZ}
G.~E. Reyes and H. Zolfaghari, \emph{Bi-Heyting algebras, toposes and
modalities}, J. Philos. Logic \textbf{25} (1996), no.~1, 25--43.
\bibitem{Soa}
R.~I. Soare, \emph{Turing computability: Theory and applications}, Theory and
Applications of Computability, Springer, Berlin, 2016.
\bibitem{Tur}
D. Turetsky, \emph{Coding in the automorphism group of a computably
categorical structure}, J. Math. Log. \textbf{20} (2020), no.~3, 2050016.
\bibitem{Turl}
A. Turlington, \emph{Computability of Heyting algebras and distributive
lattices}, Ph.D. thesis, University of Connecticut, 2010.
\end{thebibliography}
\end{document}